\documentclass[11pt,oneside,a4paper,reqno]{amsart}

\usepackage[T1]{fontenc}
\usepackage{lmodern}
\usepackage[english]{babel}
\usepackage[protrusion=true,final]{microtype}
\microtypecontext{spacing=nonfrench}

\usepackage[
  margin=28mm,
  headheight=15pt,
  headsep=8mm,
  footskip=12mm
]{geometry}
\usepackage{amsmath,amssymb,amsthm,bm}
\allowdisplaybreaks[1]
\numberwithin{equation}{section}

\usepackage{xcolor}
\usepackage{graphicx,float,caption}
\usepackage{etoolbox}

\definecolor{colThm}{HTML}{9E2A2B}
\definecolor{colDef}{HTML}{C85A17}

\DeclareCaptionFont{figuretype}{\fontsize{9pt}{11pt}\selectfont}
\theoremstyle{plain}
\newtheorem{theorem}{Theorem}[section]
\newtheorem{lemma}[theorem]{Lemma}
\newtheorem{proposition}[theorem]{Proposition}
\newtheorem{corollary}[theorem]{Corollary}

\theoremstyle{definition}

\theoremstyle{remark}
\newtheorem{remark}{Remark}[section]
\newtheorem{example}[theorem]{Example}

\newcommand{\R}{\mathbb R}
\newcommand{\eps}{\varepsilon}
\newcommand{\F}{\mathcal F}
\newcommand{\norm}[1]{\lVert #1\rVert}
\newcommand{\dd}{\,\mathrm d}
\newcommand{\step}[1]{\smallskip\noindent\textsc{#1.}\enspace}

\newcommand{\byeq}[2]{\overset{\text{\normalfont(\ref{#1})}}{#2}}
\newcommand{\bytwo}[3]{\overset{\text{\normalfont(\ref{#1}), (\ref{#2})}}{#3}}
\newcommand{\bylemma}[2]{\overset{\text{\normalfont Lem.~\ref{#1}}}{#2}}

\usepackage[
  colorlinks=true,
  linkcolor=colThm,
  citecolor=colDef,
  urlcolor=colThm,
  bookmarksnumbered=true,
  bookmarksdepth=2,
  pdfpagemode=UseOutlines
]{hyperref}
\hypersetup{
  pdftitle={Necessary and Sufficient Conditions for the Maz'ya--Shaposhnikova (MS) and Fixed-Order Bourgain--Brezis--Mironescu (BBM) Formulas in Fractional Sobolev and Besov Spaces}
}

\makeatletter
\def\l@section{\@tocline{1}{2pt}{0pt}{2em}{}}
\def\l@subsection{\@tocline{2}{0pt}{1.6em}{2.8em}{}}
\patchcmd{\@tocline}{\hfil\hbox to\@pnumwidth}
  {\kern.45em\leaders\hbox to .55em{\hss.\hss}\hfill\kern.3em\hbox to\@pnumwidth}
  {}{\PackageError{contents}{Could not set dotted leaders}{}}
\makeatother
\title[MS and fixed-order BBM formulas in fractional Sobolev and Besov spaces]
 {Necessary and Sufficient Conditions for the MS 
 and BBM formulas
 in Fractional Sobolev and Besov Spaces}
\author{Elisa Davoli}
\address{Institute of Analysis and Scientific Computing, TU Wien,
Wiedner Hauptstra\ss e 8--10, 1040 Vienna, Austria}
\email{elisa.davoli@tuwien.ac.at}

\author{Giovanni Di Fratta}
\address{Dipartimento di Matematica e Applicazioni ``R.~Caccioppoli'',
Universit\`a degli Studi di Napoli ``Federico~II'', Via Cintia,
Complesso Monte S.~Angelo, 80126 Naples, Italy}
\email{giovanni.difratta@unina.it}

\author{Rossella Giorgio}
\address{Institute of Analysis and Scientific Computing, TU Wien,
Wiedner Hauptstra\ss e 8--10, 1040 Vienna, Austria, and MedUni Wien,
W\"ahringer G\"urtel 18--20, 1090 Vienna, Austria}
\email{rossella.giorgio@student.tuwien.ac.at}

\author{Andrea Pinamonti}
\address{Dipartimento di Matematica, Universit\`a di Trento,
Via Sommarive 14, 38123 Povo (TN), Italy}
\email{andrea.pinamonti@unitn.it}
\date{December 5, 2026}

\keywords{Bourgain--Brezis--Mironescu formula; nonlocal functionals; Maz'ya--Shaposhnikova formula; fractional
Sobolev spaces; Besov spaces; kernel moment conditions}
\subjclass[2020]{Primary: 46E35, 26A33; Secondary: 46B20}

\begin{document}
\begin{abstract}
We give necessary and sufficient conditions on a family of nonnegative
kernels for the Maz'ya--Shaposhnikova (MS) formula to hold for every
function in a prescribed fractional Sobolev or Besov space on
$\mathbb{R}^N$. We establish the corresponding characterization for a
fixed-order analogue of the Bourgain--Brezis--Mironescu (BBM) formula.
The MS formula recovers twice the $p$th power of the $L^p$ norm. In
the BBM formula, the fractional order remains fixed as the kernel
varies, and the energies recover the Gagliardo seminorm in the Sobolev
case and the difference seminorm in the Besov case. For both formulas,
we determine how the kernel conditions depend on the Besov summability
exponent, including the endpoint $q=\infty$.    
\end{abstract}
\maketitle
\setcounter{tocdepth}{2}
\tableofcontents

\section{Introduction}\label{sec:intro}\label{sec:results}
\subsection{Translation energies and their two limits}

Fix an integer $N\geqslant1$ and an exponent $1\leqslant p<\infty$.
For a real-valued $u\in L^p(\R^N)$ write
$\norm{u}_p=(\int_{\R^N}|u|^p\dd x)^{1/p}$ and
$\Delta_z u(x)=u(x+z)-u(x)$ for $z\in\R^N$. We use Lebesgue measure
on $\R^N$, write $|z|$ for the Euclidean norm and denote the open ball
of radius $R>0$ about $y\in\R^N$ by $B_R(y)$, with $B_R=B_R(0)$.
For each $\eps>0$, let $\rho_\eps:\R^N\to[0,\infty]$ be measurable
and set
\begin{equation}\label{eq:F}
 \F_\eps(u)=\int_{\R^N}\norm{\Delta_z u}_p^p\,\rho_\eps(z)\dd z
 \qquad(u\in L^p(\R^N))\,.
\end{equation}
Continuity of translations in $L^p$ makes $z\mapsto\norm{\Delta_z u}_p$
continuous. Hence~\eqref{eq:F} is well defined in $[0,\infty]$ with
the convention $0\cdot\infty=0$.

The limit of this energy depends on the lengths of the translations
that the kernel selects. For fractional power kernels, two classical
endpoint results describe it. Let
$[u]_{t,p}^p=\int_{\R^N}\norm{\Delta_zu}_p^p\,|z|^{-N-tp}\dd z$ be the
$p$th power of the Gagliardo seminorm of order $0<t<1$; the space
$W^{t,p}(\R^N)$ consists of those $u\in L^p$ for which this integral is
finite. Write $|\mathbb S^{N-1}|$ for the area of the unit sphere.
Bourgain, Brezis and Mironescu (BBM)~\cite{BBM} showed that
$(1-t)[u]_{t,p}^p$ converges, as $t\uparrow1$, to a multiple of
$\norm{\nabla u}_p^p$ when $u$ and its weak gradient belong to $L^p$,
that is, when $u\in W^{1,p}(\R^N)$. At the opposite
endpoint, Maz'ya and Shaposhnikova~\cite{MS} proved that
\begin{equation}\label{eq:classical-ms}
 \lim_{t\downarrow0}t[u]_{t,p}^p
 =\frac{2|\mathbb S^{N-1}|}{p}\norm{u}_p^p
 \qquad \Bigl(u\in \textstyle\bigcup_{0<s<1}W^{s,p}(\R^N)\Bigr)\,.
\end{equation}
For the kernels $\rho_t(z)=tp\,|z|^{-N-tp}/|\mathbb S^{N-1}|$, writing
$\eps$ for $t$, this is the \emph{Maz'ya--Shaposhnikova (MS) formula}
\begin{equation}\label{eq:MSsmooth}
 \lim_{\eps\downarrow0}\F_\eps(u)=2\norm{u}_p^p\,.
\end{equation}

We also ask which kernels recover a prescribed fractional seminorm.
Here $0<s<1$ is fixed, $\eps$ varies only the kernel, and the desired
limit is $[u]_{s,p}^p$. We call this the \emph{fixed-order BBM
formula}, to distinguish it from the classical first-order limit as
$t\uparrow1$. The two questions differ in what the limit sees at finite
distances. In the MS limit, translations in any fixed ball carry no
energy in the limit, whereas the target density $|z|^{-N-sp}$ of the
fixed-order limit charges every annulus. At short distances, however,
both limits are controlled by the same estimate on small balls.

For a geometric example, let $p=1$ and let $E\subset\R^N$ be a
measurable set of finite volume and finite fractional perimeter of order
$s$, where the latter is
$\int_E\int_{\R^N\setminus E}|x-y|^{-N-s}\dd y\dd x$.
Take $u=\mathbf 1_E$, the indicator of $E$. Then $\norm{u}_1=|E|$,
while $[u]_{s,1}$ counts twice each pair with one point in $E$ and one
outside. The MS limit thus returns twice the volume of $E$, and the
fixed-order limit returns twice its fractional perimeter. The two
limits differ only in how the kernels distribute weight among the
translations.

In nonlocal variational problems and for L\'evy-type operators, kernels
are rarely pure radial powers: they may be anisotropic, truncated, or
spread over several scales. The first-order BBM limit for such families
has been studied in~\cite{DDP,GS}, and the corresponding MS results on
compactly supported smooth functions and on $W^{1,p}$ are discussed in
Section~\ref{subsec:earlier}. For these test classes,
\eqref{eq:MSsmooth} holds if and only if one unit of kernel mass
escapes to infinity,
\begin{equation}\label{cond:E}
 \lim_{\eps\downarrow0}\int_{|z|>R}\rho_\eps(z)\dd z=1
 \qquad\text{for each }R>0\,,
\end{equation}
and the local $p$-moment vanishes on every ball $B_R$,
\begin{equation}\label{cond:P}
 \lim_{\eps\downarrow0}\int_{B_R}|z|^p\rho_\eps(z)\dd z=0
 \qquad\text{for every }R>0
\end{equation}
(see Proposition~\ref{thm:smooth}).
The factor two in~\eqref{eq:MSsmooth} comes from long translations. If $u$
has compact support, then $u$ and $u(\cdot+z)$ have disjoint supports once
$|z|$ is large, and then $\norm{\Delta_z u}_p^p=2\norm{u}_p^p$. We call~\eqref{cond:E}
the \emph{escape condition}. Under this condition the
energy outside any fixed ball tends to $2\norm{u}_p^p$ for every
$u\in L^p$ (Lemma~\ref{lem:infinity}). For a given $u$, the global MS
formula is therefore equivalent to the vanishing of the energy on each
fixed ball. Which kernels force this local energy to vanish for
\emph{every} function in a fractional space?

For $u\in W^{s,p}$ with $0<s<1$, the condition~\eqref{cond:P} that
suffices on $W^{1,p}$ no longer controls the energy:
Example~\ref{ex:divergent} gives a family satisfying~\eqref{cond:E} and~\eqref{cond:P}
and a fixed $u\in W^{s,p}$ whose energies are unbounded
as $\eps\downarrow0$. Requiring instead that
$\int_{B_1}|z|^{sp}\rho_\eps(z)\dd z$ tend to zero would exclude valid
kernels. Even when the MS formula holds on all of $W^{s,p}$, this
moment can diverge logarithmically (Example~\ref{ex:divergent}) or be
infinite for every small $\eps$ (Example~\ref{ex:besov-infinite}).

The answer depends on how the kernel moment is distributed over
scales. On $W^{s,p}$ it suffices to bound the moment on each ball
separately, uniformly in the radius. On $B^s_{p,q}$ with $p<q<\infty$
the $q/(q-p)$th powers of the same ball quantities must in addition be
summable over dyadic radii. At $q=\infty$, under the escape condition~\eqref{cond:E}, the
right condition is precisely the vanishing of the local $sp$-moment.

\subsection{The MS formula on fractional Sobolev and Besov spaces}\label{subsec:results}
Fix $0<s<1$. We equip $W^{s,p}(\R^N)$ with the norm
$\norm{u}_p+[u]_{s,p}$, where
\begin{equation}\label{eq:seminorm}
 [u]_{s,p}^p=\int_{\R^N}\frac{\norm{\Delta_z u}_p^p}{|z|^{N+sp}}\dd z\,.
\end{equation}
We omit $\R^N$ from the notation for function spaces when the domain is clear.

\begin{theorem}\label{thm:fractional}
Formula~\eqref{eq:MSsmooth} holds for every $u\in W^{s,p}(\R^N)$ if and
only if~\eqref{cond:E} holds and there exist $M<\infty$ and $\eps_0>0$
such that
\begin{equation}\label{cond:B}
 \frac{1}{R^{p(1-s)}}\int_{B_R}|z|^p\rho_\eps(z)\dd z\leqslant M
 \qquad(0<R\leqslant1,\ 0<\eps<\eps_0)\,.
\end{equation}
In this case, for every $u\in W^{s,p}(\R^N)$ and every $R>0$,
\begin{equation}\label{eq:autolocal}
 \lim_{\eps\downarrow0}\int_{B_R}\norm{\Delta_z u}_p^p\,\rho_\eps(z)\dd z=0\,,
\end{equation}
and there is $C<\infty$ such that, for all sufficiently small $\eps$,
\begin{equation}\label{eq:uniformF}
 \F_\eps(u)\leqslant C\bigl(\norm{u}_p^p+[u]_{s,p}^p\bigr)
 \qquad\text{for every }u\in W^{s,p}(\R^N)\,.
\end{equation}
\end{theorem}
\smallskip\noindent\textit{Proof in Section~\ref{proof:thm:fractional}, p.~\pageref{proof:thm:fractional}.}
Step~1 establishes the local limit, the full limit and the uniform
estimate; Step~2 recovers the two kernel conditions.

We call~\eqref{cond:B} the \emph{ball condition}. The factor
$R^{p(1-s)}$ comes from scaling. A smooth bump $v_R$ of radius $R$,
normalized so that $[v_R]_{s,p}$ does not depend on $R$, has
$\norm{\Delta_z v_R}_p^p$ bounded above and below by fixed positive
multiples of $|z|^p/R^{p(1-s)}$ for $|z|\leqslant R$
(Lemma~\ref{lem:bump}). The quotient in~\eqref{cond:B} is therefore
comparable to the energy that $\F_\eps$ assigns to $v_R$ through
translations shorter than $R$, and~\eqref{cond:B} asks that this energy
stay bounded uniformly in the radius.

Why does a uniform bound force the local energy of each fixed $u$ to
vanish? Lemma~\ref{lem:ball} bounds the energy on $B_a$ by a constant
times the contribution of $B_{4a}$ to $[u]_{s,p}^p$, and this
contribution tends to zero as $a\downarrow0$ because the Gagliardo
integrand is integrable. For each fixed $a>0$, on the other hand, the
escape condition sends the kernel mass on $a\leqslant|z|<R$ to zero.
The sufficiency proof takes these two limits in turn: first
$\eps\downarrow0$ at fixed $a$, then $a\downarrow0$.

\begin{remark}\label{rem:B-vs-P}
Together with~\eqref{cond:E}, the ball condition implies~\eqref{cond:P}
(Lemma~\ref{lem:split}). The converse fails: Example~\ref{ex:divergent}
gives kernels satisfying~\eqref{cond:E} and~\eqref{cond:P} whose quotient in~\eqref{cond:B}
diverges at the moving radius $R=\eps$, together with a single
$u\in W^{s,p}$ for which $\limsup_{\eps\downarrow0}\F_\eps(u)=\infty$. Since
the quotient in~\eqref{cond:B} decreases as $s$ increases, the condition is
weaker for smoother functions, in agreement with the inclusion
$W^{s',p}\subset W^{s,p}$ for $s<s'<1$.
\end{remark}

\begin{remark}\label{rem:classical}
For the kernels $\rho_t$ of~\eqref{eq:classical-ms}, polar coordinates give
$\int_{|z|>R}\rho_t(z)\dd z=R^{-tp}\to1$ as $t\downarrow0$, and, for
$0<t<s$ and $0<R\leqslant1$,
\begin{equation}\label{eq:display-1}
 \frac{1}{R^{p(1-s)}}\int_{B_R}|z|^p\rho_t(z)\dd z
 =\frac{tp}{R^{p(1-s)}}\int_0^R r^{p(1-t)-1}\dd r
 =\frac{t}{1-t}\,R^{p(s-t)}\leqslant\frac{t}{1-t}\,.
\end{equation}
Theorem~\ref{thm:fractional} therefore recovers~\eqref{eq:classical-ms} on
each $W^{s,p}$.
\end{remark}

The local $sp$-moment does govern the limit on a larger class of
functions. To see this we turn to Besov spaces, which measure
translations scale by scale at the dyadic radii $2^{-j}$,
$j=0,1,\ldots$. For a scalar sequence $a=(a_j)_{j\geqslant0}$, set
$\|a\|_{\ell^r}=(\sum_{j\geqslant0}|a_j|^r)^{1/r}$ if $1\leqslant r<\infty$
and $\|a\|_{\ell^\infty}=\sup_{j\geqslant0}|a_j|$. The space $\ell^r$
consists of the sequences with finite norm. For $1\leqslant q\leqslant\infty$,
$u\in L^p(\R^N)$ and $t>0$, we use the modulus of continuity and the
inhomogeneous Besov norm~\cite{Triebel}
\begin{equation}\label{eq:besov-norm}
 \omega_p(u,t)=\sup_{|h|\leqslant t}\norm{\Delta_hu}_p,\qquad
 \norm{u}_{B^s_{p,q}}
 =\norm{u}_p+
 \big\|\big(2^{js}\omega_p(u,2^{-j})\big)_{j\geqslant0}\big\|_{\ell^q}\,.
\end{equation}
The space
$B^s_{p,q}(\R^N)$ consists of the functions with finite norm~\eqref{eq:besov-norm};
for $q=p$ it coincides with $W^{s,p}(\R^N)$, with
equivalent norms~\cite{Triebel}.

\begin{theorem}\label{thm:besov}
Formula~\eqref{eq:MSsmooth} holds for every $u\in B^s_{p,q}(\R^N)$
if and only if the escape condition~\eqref{cond:E} holds together with the
following condition, according to the value of $q$.
\begin{enumerate}
\item[\textup{(i)}] If $1\leqslant q\leqslant p$: the ball condition~\eqref{cond:B}.
\item[\textup{(ii)}] If $p<q<\infty$: there exists $\eps_0>0$ such that
\begin{equation}\label{eq:besov-middle}
 \sup_{0<\eps<\eps_0}\int_0^1
 \left(\frac{1}{R^{p(1-s)}}\int_{B_R}|z|^p\rho_\eps(z)\dd z\right)^{q/(q-p)}
 \frac{\mathrm dR}{R}<\infty\,.
\end{equation}
\item[\textup{(iii)}] If $q=\infty$: the local $sp$-moment vanishes,
\begin{equation}\label{eq:besov-endpoint}
 \lim_{\eps\downarrow0}\int_{B_1}|z|^{sp}\rho_\eps(z)\dd z=0\,.
\end{equation}
\end{enumerate}
In each case~\eqref{cond:P} holds, the local energy~\eqref{eq:autolocal}
vanishes for every $u\in B^s_{p,q}$ and every $R>0$, and there is $C<\infty$
such that, for all sufficiently small $\eps$,
\begin{equation}\label{eq:besov-uniform}
 \F_\eps(u)\leqslant C\norm{u}_{B^s_{p,q}}^p
 \qquad\text{for every }u\in B^s_{p,q}(\R^N)\,.
\end{equation}
\end{theorem}
\smallskip\noindent\textit{Proof in Section~\ref{proof:thm:besov}, p.~\pageref{proof:thm:besov}.}
For (i), (ii) and (iii), see respectively Steps~1, 2 and~3 of
Lemma~\ref{lem:ms-besov-suff} for sufficiency and Steps~3, 4 and~5
of Lemma~\ref{lem:ms-besov-nec} for necessity. The local limit at
every radius and the uniform bound follow in Steps~1 and~4 of the
sufficiency proof.

To compare the three conditions, split the local $sp$-moment into the
dyadic annular moments
$m_{\eps,j}=\int_{2^{-j-1}<|z|\leqslant2^{-j}}|z|^{sp}\rho_\eps(z)\dd z$,
$j\geqslant0$. In each regime, the condition on $(m_{\eps,j})_j$ is
formulated in the sequence space that pairs with the $p$th powers of
the translation sizes $2^{js}\omega_p(u,2^{-j})$ of the test
functions.

For $q\leqslant p$, the inclusion $B^s_{p,q}\subset W^{s,p}$ shows that
the Sobolev ball bound suffices. It is also necessary, because the
smaller test space still detects each radius: bumps at all radii have
uniformly bounded $B^s_{p,1}$ norms, and Lemma~\ref{lem:besov-tests}
places separated copies of them in one test function. In this range the
ball bound is equivalent to uniform boundedness of the annular moments
(Remark~\ref{rem:dyadic}).

For $p<q<\infty$, the $p$th powers of the translation sizes belong to
$\ell^{q/p}$, and H\"older's inequality pairs them with kernel moments
in the conjugate space $\ell^{q/(q-p)}$. The integral in~\eqref{eq:besov-middle}
is the continuous form of this pairing: it
raises the ball quotient to the power $q/(q-p)$ and integrates over
radii against $\mathrm dR/R$. Under~\eqref{cond:E}, its uniform
boundedness is equivalent to a uniform $\ell^{q/(q-p)}$ bound on the
annular moments (Lemma~\ref{lem:dyadic} and Remark~\ref{rem:dyadic}).

At $q=\infty$ a function in $B^s_{p,\infty}$ may have
$\norm{\Delta_zu}_p$ of exact order $|z|^s$ at every scale, so its
translation sizes need not decay. Under~\eqref{cond:E}, the MS formula
then holds exactly when the $\ell^1$ norm
$\sum_{j\geqslant0}m_{\eps,j}=\int_{B_1}|z|^{sp}\rho_\eps\dd z$ tends
to zero. Table~\ref{tab:regimes} summarizes the three regimes.

\begin{table}[H]
\centering
\renewcommand{\arraystretch}{1.3}
\begin{tabular}{lll}
\hline
Space & Condition (with~\eqref{cond:E}) & Annular moments $(m_{\eps,j})_j$ \\
\hline
$W^{s,p}$, and $B^s_{p,q}$ with $q\leqslant p$ & ball condition~\eqref{cond:B} & bounded in $\ell^\infty$ \\
$B^s_{p,q}$ with $p<q<\infty$ & scale integral~\eqref{eq:besov-middle} & bounded in $\ell^{q/(q-p)}$ \\
$B^s_{p,\infty}$ & $sp$-moment~\eqref{eq:besov-endpoint} & tend to $0$ in $\ell^1$ \\
\hline
\end{tabular}
\caption{The local conditions in Theorems~\ref{thm:fractional}
and~\ref{thm:besov}. Bounds are uniform for small $\eps$. For comparison, on
$W^{1,p}$ the corresponding condition is~\eqref{cond:P}.}
\label{tab:regimes}
\end{table}

\begin{remark}\label{rem:nested}
Assume the escape condition~\eqref{cond:E}. Since
$B^s_{p,q}\subset B^s_{p,q'}$ for $q\leqslant q'$, the local condition
for $q'$ in Theorem~\ref{thm:besov} implies the local condition for $q$.
Example~\ref{ex:besov-strict} shows that every threshold occurs: for each
$q_0\in[p,\infty]$ there are kernels for which~\eqref{eq:MSsmooth} holds on
$B^s_{p,q}$ exactly when $q\leqslant q_0$. The same example also gives
kernels for which the formula holds for every finite $q$ and fails at
$q=\infty$. The classical kernels satisfy
condition~(iii), because $\int_{B_1}|z|^{sp}\rho_t(z)\dd z=t/(s-t)\to0$, so~\eqref{eq:classical-ms}
holds on $B^s_{p,\infty}$ as well.
\end{remark}

\subsection{The fixed-order BBM formula for finite exponents}
On the Sobolev space the criterion is short to state. For
$\F_\eps(u)\to[u]_{s,p}^p$ to hold for every $u\in W^{s,p}$, one needs
the same ball bound~\eqref{cond:B} as in Theorem~\ref{thm:fractional}.
In addition, away from the origin the even parts of the kernels must
converge vaguely to $|z|^{-N-sp}\dd z$, and their mass outside $B_1$
must tend to $|\mathbb S^{N-1}|/(sp)$, the mass of this density there.
These three conditions are also sufficient. This is the case $q=p$ of
the following theorem.

To state the general result, observe that
$\norm{\Delta_{-z}u}_p=\norm{\Delta_z u}_p$ by translation invariance.
Every energy considered here therefore sees only the even measure
\begin{equation}\label{eq:fixed-even}
 \dd\mu_\eps(z)=\tfrac12\big(\rho_\eps(z)+\rho_\eps(-z)\big)\dd z\,.
\end{equation}
For a numerical limit the choice of seminorm matters. We use the
first-difference seminorms
\begin{equation}\label{bes-def}
 \begin{split}
 [u]_{B^s_{p,q}}&=\left(\int_{\R^N}
   \frac{\|\Delta_z u\|_p^q}{|z|^{N+sq}}\dd z\right)^{1/q},\\
 [u]_{B^s_{p,\infty}}&=\sup_{z\ne0}\frac{\|\Delta_z u\|_p}{|z|^s}\,.
 \end{split}
\end{equation}
By Lemma~\ref{lem:bes-norms}, adding $\norm{u}_p$ gives a norm
equivalent to~\eqref{eq:besov-norm}, and at $q=p$ the $p$th power of
the seminorm is exactly~\eqref{eq:seminorm}~\cite{Triebel}. For finite
$q$ the energy must integrate the $q$th power of the translation norm:
multiplying $u$ by a scalar $a$ multiplies the target
$[u]_{B^s_{p,q}}^q$ by $|a|^q$, whereas~\eqref{eq:F} scales by
$|a|^p$.

\begin{theorem}\label{bes-main}
Let $1\leqslant p,q<\infty$ and $0<s<1$. The convergence
\begin{equation}\label{bes-conv}
 \int_{\R^N}\|\Delta_z u\|_p^q\dd\mu_\eps(z)\xrightarrow[\eps\downarrow0]{} [u]_{B^s_{p,q}}^q
 \qquad\text{for every } u\in B^s_{p,q}(\R^N)
\end{equation}
is equivalent to the following three conditions.
\begin{enumerate}
\item For some $M<\infty$ and $\eps_0>0$,
\begin{equation}\label{bes-ball}
 \int_{B_R}|z|^q\dd\mu_\eps(z)\leqslant M R^{q(1-s)}
 \qquad(0<R\leqslant1,\ 0<\eps<\eps_0)\,.
\end{equation}
\item For every continuous $\psi$ compactly supported away from zero,
\begin{equation}\label{bes-vague}
 \lim_{\eps\downarrow0}\int\psi\dd\mu_\eps
 =\int_{\R^N}\psi(z)|z|^{-N-sq}\dd z\,.
\end{equation}
\item The mass outside the unit ball satisfies
\begin{equation}\label{bes-tail}
 \lim_{\eps\downarrow0}\mu_\eps(\{|z|>1\})=\frac{|\mathbb S^{N-1}|}{sq}\,.
\end{equation}
\end{enumerate}
\end{theorem}
\smallskip\noindent\textit{Proof in Section~\ref{proof:bes-main}, p.~\pageref{proof:bes-main}.}
Lemma~\ref{lem:mixed-suff} gives sufficiency. Necessity of conditions
(1), (2) and (3) is proved in Lemmas~\ref{lem:mixed-moment},
\ref{lem:mixed-annuli} and~\ref{lem:mixed-exterior}, respectively.

In~\eqref{bes-vague} the test functions belong to
$C_c(\R^N\setminus\{0\})$, and each test integral is understood to be
finite for all sufficiently small $\eps$; under~\eqref{bes-ball} and~\eqref{bes-tail}
the measures are in fact uniformly bounded on each
compact set away from zero. The ball and exterior tests may equally be
performed with $\rho_\eps(z)\dd z$, since their weights are even. The
constant in~\eqref{bes-tail} is the integral of the limiting density
over $|z|>1$; adding or subtracting a bounded annulus then gives the
limit of the mass outside $B_R$ for every $R>0$
(Lemma~\ref{lem:annuli-tails}).

The three conditions play distinct roles. The ball bound controls the
short translations of a rough function. On every annulus bounded away
from zero, convergence against continuous tests identifies the
interaction profile. The exterior test detects mass that escapes every
such annulus to infinity. None of them requires pointwise convergence
of the densities: the oscillating kernel~\eqref{eq:fixed-osc} passes
all three tests although its oscillations persist almost everywhere.

For $\Gamma$-convergence in strong $L^p$, the ball bound can be
weakened. Theorem~\ref{thm:fixed-gamma} shows that the energies in~\eqref{bes-conv}
$\Gamma$-converge to $[u]_{B^s_{p,q}}^q$ if and only if~\eqref{bes-vague}
and~\eqref{bes-tail} hold and
$\lim_{a\downarrow0}\limsup_{\eps\downarrow0}\int_{B_a}|z|^q\dd\mu_\eps=0$.
This is equivalent to convergence on $C_c^\infty(\R^N)$, and by
Example~\ref{ex:fixed-gamma} it is strictly weaker than the pointwise
convergence~\eqref{bes-conv} on $B^s_{p,q}$.

\subsection{The supremum endpoint and Besov test spaces}
At $q=\infty$ the seminorm in~\eqref{bes-def} is a supremum over
translations. The natural analogue of the energy samples the
translation quotient on the support of the kernel:
\begin{equation}\label{sup-def}
 S_\eps(u)=\operatorname*{ess\,sup}_{z\ne0}^{\mu_\eps}
             \frac{\|\Delta_z u\|_p}{|z|^s}\,.
\end{equation}
Here the essential supremum is the least nonnegative upper bound valid
$\mu_\eps$-almost everywhere, so the functional depends on $\mu_\eps$
only through the translations in its support.

\begin{theorem}\label{sup-main}
The limit $S_\eps(u)\to[u]_{B^s_{p,\infty}}$ holds for every fixed
$u\in B^s_{p,\infty}(\R^N)$ if and only if every open ball whose closure
avoids zero has positive $\mu_\eps$-mass for all sufficiently small $\eps$.
The threshold may depend on the ball.
\end{theorem}
\smallskip\noindent\textit{Proof in Section~\ref{proof:sup-main}, p.~\pageref{proof:sup-main}.}
No moment or mass condition enters: the density
$\rho_\eps(z)=\mathbf 1_{\{z_1>0\}}$, where $z_1$ is the first
coordinate, has symmetrization $1/2$ almost everywhere, and it already
samples the full supremum at every $\eps$ because the translation
quotient is continuous away from zero.

In Theorem~\ref{bes-main} the exponent $q$ enters the energy. One can
instead keep the original $p$-energy~\eqref{eq:F} and only require the
test functions to belong to $B^s_{p,q}$. The answer is then governed by
the case $q=p$ of Theorem~\ref{bes-main}.
\begin{corollary}\label{bes-tests}
Fix $1\leqslant q\leqslant\infty$. The limit
$\F_\eps(u)\to[u]_{s,p}^p$ holds for every $u\in B^s_{p,q}$, with
$+\infty$ allowed, if and only if~\eqref{bes-ball}--\eqref{bes-tail}
hold with exponent $p$ in place of $q$. All limits are finite when
$q\leqslant p$. For $q>p$ the limit is finite precisely at the functions
of $W^{s,p}$ and equals $+\infty$ at the other functions of $B^s_{p,q}$.
\end{corollary}
\smallskip\noindent\textit{Proof in Section~\ref{proof:bes-tests}, p.~\pageref{proof:bes-tests}.}

\subsection{Related work}\label{subsec:earlier}

At the Bourgain--Brezis--Mironescu endpoint, Ponce~\cite{Ponce}
related nonlocal difference quotients to Sobolev regularity and
$\Gamma$-convergence. Davoli, Di Fratta and Pagliari~\cite{DDP}
used Fourier analysis to characterize the quadratic case.
Foghem~\cite[Theorem~9.6]{Fog} treated radial kernels, and Gennaioli and
Stefani~\cite{GS} obtained sharp conditions for first-order $p$-energies,
including anisotropic limits. The choice of interaction also matters in
applications. Kubin, Saracco and Stefani~\cite{KSS} obtained a weighted
Dirichlet energy as the $\Gamma$-limit when the two points in each
fractional interaction carry spatial weights. In micromagnetics, Davoli,
Di Fratta and Giorgio~\cite{DDGexchange} recovered a local chiral exchange
term from an antisymmetric interaction. For the translation energy~\eqref{eq:F},
by contrast, the identity
$\norm{\Delta_{-z}u}_p=\norm{\Delta_z u}_p$ makes the odd part of the
kernel invisible, so even complete knowledge of the energies identifies
only the even part of the kernel. Other endpoint results concern
higher-order Besov norms~\cite{KMX} and fractional heat
flows~\cite{CDKNP}.

At the small-order endpoint, the behavior at infinity can depend on
both the ambient space and the function. Han, Pinamonti, Xu and
Zambanini~\cite{HanPinamontiXuZambanini2025} related the MS formula on
metric measure spaces to volume growth through generalized Bishop--Gromov
inequalities. On spaces of homogeneous type with weak reverse doubling,
Nakai, Tang, Yang, Yuan and Zhu~\cite{NTYYZ} obtained two-sided
estimates for ball quasi-Banach function norms from fractional
differences as the order tends to zero. Davoli, Fanizza and
Picerni~\cite{DFPper} considered quadratic energies counting pairs
with at least one point in a bounded Lipschitz domain. Their limit
records a mass at infinity even when the function is not globally in
$L^2$, and on indicators it recovers the small-order asymptotics of
fractional perimeters. Pinamonti~\cite{Pinamonti2026} described the
corresponding role of the values sampled at infinity for metric-valued
maps. Here the domain is $\R^N$ and the functions are globally in
$L^p$. Long translations then have a universal limit,
$\norm{\Delta_z u}_p^p\to2\norm{u}_p^p$ as $|z|\to\infty$
by~\eqref{eq:translationinfinity}.
What remains to determine is how much mass the kernel may carry at
short distances for every function in a given fractional space.

For the Euclidean translation energies considered here, the criteria in
the smooth and first-order settings are known. In our earlier
work~\cite[Theorem~2.1 and Corollary~2.8]{DDGP}, we showed that the escape
condition~\eqref{cond:E} and the vanishing local $p$-moment~\eqref{cond:P}
are equivalent to the validity of~\eqref{eq:MSsmooth}
together with~\eqref{eq:autolocal} on $C_c^\infty(\R^N)$ and on
$W^{1,p}(\R^N)$. Liu and Zhang~\cite[Theorems~1.8 and~4.1]{LZ}
consider sequences of kernels locally integrable away from zero.
For an arbitrary positive finite power of $\norm{\Delta_z f}_p$, they
characterize both pointwise convergence on $W^{1,p}$ and
$\Gamma$-convergence on that space in the strong $L^p$ topology.
For the power $p$, their kernel conditions are~\eqref{cond:E} and~\eqref{cond:P},
and their necessity proof uses only the global limit
on smooth tests.

For $W^{s,p}(\R^N)$ with $0<s<1$, the conditions~\eqref{cond:E}
and~\eqref{cond:P} can hold even when the energy diverges along a sequence
for a fixed function in $W^{s,p}(\R^N)$
(Example~\ref{ex:divergent}). In~\cite[Theorem~3.1 and Remark~3.2]{DDGP},
we obtained sufficiency by combining mass escape with the vanishing of the
local $sp$-moment. For the converse, our earlier theorem assumed both the global and
the local energy limits, together with the weighted normalization
\begin{equation}\label{eq:oldnorm}
 \lim_{\eps\downarrow0}\int_{\R^N}
 \min\{1,|z|^{sp}\}\rho_\eps(z)\dd z=1\,.
\end{equation}
Under this normalization, \cite[Theorem~3.7 and Lemma~3.3]{DDGP}
identifies the vanishing $sp$-moment. Corollary~\ref{cor:A} obtains
the normalized converse from the global formula alone.

In~\cite[Remark~3.3]{DDGP}, we asked whether the local energy limit~\eqref{eq:autolocal}
on $W^{s,p}(\R^N)$ alone forces the local $sp$-moment
to vanish. A referee of~\cite{DDGP} pointed out a counterexample in which
the moment stays equal to one. Examples~\ref{ex:divergent}
and~\ref{ex:besov-infinite} show that it can even diverge or be infinite
for every small $\eps$ while the formula still holds on $W^{s,p}(\R^N)$.
Theorems~\ref{thm:fractional} and~\ref{thm:besov} give the exact kernel
conditions without the normalization~\eqref{eq:oldnorm}. On
$W^{s,p}(\R^N)$ the relevant condition is a uniform bound on the rescaled
$p$-moment over balls. On $B^s_{p,q}(\R^N)$ the condition depends on $q$,
and at $q=\infty$ the local $sp$-moment must vanish.

A fixed fractional seminorm also arises in the small-time behavior of
fractional heat kernels. In the quadratic case, for example, Gennaioli
and Stefani~\cite[Theorems~1.4 and~1.7 and Section~6.2]{GS} recover a
multiple of $[u]_{s,2}^2$ from the heat kernel of $(-\Delta)^s$ after
division by time. Their general nonlocal convergence
theorem~\cite[Theorem~1.4]{GS} allows a prescribed limiting density;
its assumptions concern the effective kernel $\rho_t(z)/|z|^p$ in their
notation. For the density $|z|^{-N-sp}$, they require almost-everywhere
convergence of this kernel to the density and domination by a fixed
multiple of it. Under these assumptions they obtain both pointwise and
strong-$L^p$ $\Gamma$-convergence, and they explicitly leave open the
question of sharp hypotheses for nonlocal limits.

Theorem~\ref{bes-main} answers the pointwise question for this
fractional density, and more generally for the mixed Besov difference
energies; Theorem~\ref{thm:fixed-gamma} answers the corresponding
question for $\Gamma$-convergence in strong $L^p$. Neither requires
pointwise convergence or domination of the densities. Liu and
Zhang~\cite{LZ} also allow an exponent on the difference norm that is
independent of $p$. Their MS characterization concerns smooth and
first-order tests, and their BBM limits are local energies of
directional derivatives. At fixed fractional order, by contrast, the
target itself retains differences at every translation length.

\subsection{Strategy of the proofs}
The proofs of the two MS criteria treat long and short translations
separately. Section~\ref{sec:prelim} collects translation estimates and
the rescaled bumps $v_R$. Section~\ref{sec:smooth} shows that, under~\eqref{cond:E},
the energy outside any fixed ball has the correct limit
for every $L^p$ function, and that smooth tests already force~\eqref{cond:E}.
For either MS criterion it therefore remains to control
the energy near the origin.

For sufficiency, Section~\ref{sec:fractional} bounds this local energy
by the part of the Gagliardo seminorm coming from short translations
(Lemma~\ref{lem:ball}). The kernel may concentrate in a few directions,
while the seminorm averages over all of them; writing each short
translation as a sum of two translations of comparable length and
averaging over these decompositions bounds the largest difference at a
given scale by an integral over a full annulus.
Section~\ref{sec:besov} bounds the local energy by a sum over dyadic
scales, in which each term pairs a ball moment with a translation size.

For necessity, the radius at which a condition fails may move with
$\eps$, whereas~\eqref{eq:MSsmooth} concerns one fixed function. We
therefore place bumps of the offending radii far apart in space, so
that their local energies add, and sum them with small coefficients. In
the Besov case the coefficients can be chosen independently, which
detects summability over the radii. Section~\ref{sec:examples} treats
normalized kernels and the kernels of Example~\ref{ex:divergent}, and
Section~\ref{sec:besov-examples} shows that the dependence on $q$ in
Theorem~\ref{thm:besov} is sharp.

For the fixed-order limit, Lemma~\ref{lem:ball} gives the same
short-translation estimate with the outer exponent $q$. The converse in
Section~\ref{sec:fixed} separates two questions. A sum of separated
bumps detects the ball bound, whereas smooth tests alone determine the
even kernel measure away from the origin and its exterior mass. To
identify that measure we compare the energies of the sum and of the
difference of two bumps: they differ only through the translations that
carry one bump onto the other, and varying the width and separation of
the bumps tests every compactly supported continuous function away from
the origin. In Section~\ref{sec:fixed-end}, a cutoff sinusoid detects a
ball missed by the even measure: its normalized difference at the
center of the ball exceeds every value outside the ball and its
reflection. Section~\ref{sec:fixed-gamma} proves the
$\Gamma$-convergence criterion; there the ball bound is not needed,
because recovery sequences may be mollified and smooth functions see
short translations only through the $q$-moment on small balls.

\section{Translation estimates}\label{sec:prelim}

Two estimates on translation differences lie behind the ball criteria.
An upper bound, obtained by averaging over directions, controls the
energy of an arbitrary function. A lower bound for a single rescaled
bump shows how a test function detects the kernel moment at its own
radius. We also record what the escape condition implies on a fixed
annulus.

\subsection{Differences and Besov norms}
For $u,v\in L^p(\R^N)$ and $z\in\R^N$, the reverse triangle inequality and
translation invariance of the $L^p$ norm give
\begin{equation}\label{eq:translation-comparison}
 \big|\norm{\Delta_z u}_p-\norm{\Delta_z v}_p\big|
 \leqslant\norm{\Delta_z(u-v)}_p\leqslant2\norm{u-v}_p\,.
\end{equation}
Writing a translation by $kh$ as $k$ successive translations by $h$ yields
the telescoping bound
\begin{equation}\label{eq:general-telescope}
 \norm{\Delta_{kh}f}_p\leqslant k\norm{\Delta_h f}_p
 \qquad(f\in L^p,\ h\in\R^N,\ k=1,2,\ldots)\,.
\end{equation}
We denote by $W^{1,p}(\R^N)$ the space of functions in $L^p(\R^N)$ whose
weak gradient $\nabla u$ lies in $L^p(\R^N;\R^N)$, equipped with the
Euclidean norm on gradient values. For $f\in W^{1,p}(\R^N)$ and $h\in\R^N$,
\begin{equation}\label{eq:firstorder}
 \norm{\Delta_h f}_p\leqslant |h|\norm{\nabla f}_p\,.
\end{equation}
For a smooth function, integrate the directional derivative along
the segment from $x$ to $x+h$ and apply Minkowski's integral inequality;
approximation in $W^{1,p}$ gives~\eqref{eq:firstorder} for general $f$.
Together with~\eqref{eq:translation-comparison} this yields
\begin{equation}\label{eq:smooth-inclusion}
 \omega_p(f,t)\bytwo{eq:translation-comparison}{eq:firstorder}{\leqslant}
 \min\{2\norm{f}_p,\,t\norm{\nabla f}_p\}
 \qquad(f\in W^{1,p},\ t>0)\,.
\end{equation}
At $t=2^{-j}$ the second bound gives
$2^{js}\omega_p(f,2^{-j})\leqslant 2^{-j(1-s)}\norm{\nabla f}_p$.
The right side is summable in $j$, so~\eqref{eq:besov-norm} gives the
continuous inclusions $W^{1,p}\subset B^s_{p,1}\subset B^s_{p,q}$ for
every $1\leqslant q\leqslant\infty$. In particular, all our test spaces
contain $C_c^\infty(\R^N)$.

The MS proofs measure the largest translation difference at each
dyadic scale, whereas the fixed-order limit integrates the differences
over all displacements. The following comparison shows that the two
descriptions define the same Besov space. Its proof contains the
averaging estimate~\eqref{eq:bes-sampled-average}, which is used again
in Lemma~\ref{lem:ball}.
\begin{lemma}\label{lem:bes-norms}
For $1\leqslant q\leqslant\infty$ the norm in~\eqref{eq:besov-norm}
is equivalent to $\norm{u}_p+[u]_{B^s_{p,q}}$ with~\eqref{bes-def}.
At $q=p$ the latter seminorm equals $[u]_{s,p}$.
\end{lemma}

\begin{proof}
First let $q<\infty$. For $2^{-j-1}<|z|\leqslant2^{-j}$ the difference
norm is at most $\omega_p(u,2^{-j})$. The integral of $|z|^{-N-sq}$
on this annulus equals a constant times $2^{jsq}$. Summing over
$j\geqslant0$ bounds the integral on $B_1$ by the $q$th power of the
sequence norm in~\eqref{eq:besov-norm}, up to a constant. Outside $B_1$, use
$\norm{\Delta_z u}_p\leqslant2\norm{u}_p$ and the integrability
of $|z|^{-N-sq}$ there.

For the converse, fix $t>0$ and $|z|\leqslant t$, and decompose the
translation by $z$ into translations by $w$ and $z-w$. For
$2t<|w|<3t$ both lengths lie between $t$ and $4t$. Apply the triangle
inequality, raise it to the power $q$, and average in $w$ over this
annulus, whose volume is $(3^N-2^N)|B_1|t^N$; in the second term change
variables to $h=z-w$. Taking the supremum over $|z|\leqslant t$ and
using $|h|^{N+sq}\leqslant (4t)^{N+sq}$ in the resulting integral gives
\begin{equation}\label{eq:bes-sampled-average}
 t^{-sq}\omega_p(u,t)^q\leqslant C_{N,q}
 \int_{t<|h|<4t}\frac{\norm{\Delta_hu}_p^q}{|h|^{N+sq}}\dd h\,.
\end{equation}
Here one may take $C_{N,q}=2^q4^{N+q}/((3^N-2^N)|B_1|)$, since $s<1$.
As $t$ runs through $2^{-j}$, $j\geqslant0$, each $h\ne0$ belongs to at
most two of the open annuli $t<|h|<4t$, so summation gives the reverse
bound. When $q=\infty$, the bound
$\omega_p(u,t)\leqslant t^s[u]_{B^s_{p,\infty}}$ gives one direction.
For the other, place each $0<|z|\leqslant1$ between consecutive dyadic
radii and use the larger radius in the modulus, at a cost of at most
$2^s$. The translations $|z|>1$ contribute at most $2\norm{u}_p$.
Finally, at $q=p$ the integrands in~\eqref{bes-def} and~\eqref{eq:seminorm}
coincide.
\end{proof}

\subsection{The escape condition}
Under~\eqref{cond:E}, the exterior kernel mass $\int_{|z|>R}\rho_\eps(z)\dd z$
is finite for small $\eps$ and converges to $1$ for every $R>0$. Subtracting
the tails at two radii $0<a<R$ shows that the kernel mass on
every fixed annulus vanishes:
\begin{equation}\label{eq:annulus-mass}
 \int_{a\leqslant|z|\leqslant R}\rho_\eps(z)\dd z\byeq{cond:E}{\longrightarrow}0
 \qquad (0<a<R)\,.
\end{equation}
The boundary spheres have zero mass because the kernels are densities.
To deduce~\eqref{cond:P}, it remains to control a ball around the origin.

\begin{lemma}\label{lem:split}
If~\eqref{cond:E} and~\eqref{cond:B} hold, then so does~\eqref{cond:P}.
\end{lemma}

\begin{proof}
Fix $R>0$ and $0<a<\min\{R,1\}$. On $B_a$ the $p$-moment is at most
$Ma^{p(1-s)}$ by~\eqref{cond:B}, whereas on $\{a\leqslant|z|<R\}$ it is at
most $R^p$ times the mass of the annulus. Passing to the limit superior as
$\eps\downarrow0$,
\begin{equation}\label{eq:splitmoment}
 \limsup_{\eps\downarrow0}\int_{B_R}|z|^p\rho_\eps(z)\dd z
 \bytwo{cond:B}{eq:annulus-mass}{\leqslant} Ma^{p(1-s)}\,.
\end{equation}
Since $a>0$ is arbitrary and $p(1-s)>0$, letting $a\downarrow0$ gives~\eqref{cond:P}.
\end{proof}

\subsection{A rescaled bump}
A failure of either ball bound may occur in a thin set of directions.
To detect it, we need a test function at every radius whose
translation differences admit the same lower bound in every direction.

Fix a nonnegative function $\varphi\in C_c^\infty(B_{1/4})$ with
$\norm{\varphi}_p=1$, and for each $R>0$ define
\begin{equation}\label{eq:display-2}
 v_R(x)=R^{s-N/p}\varphi(x/R)\qquad(x\in\R^N)\,.
\end{equation}
The exponent $s-N/p$ makes the Gagliardo seminorm independent of $R$:
changing variables in the $L^p$ norm and in~\eqref{eq:seminorm} yields
\begin{equation}\label{eq:bump-scaling}
 \norm{v_R}_p^p=R^{sp},\qquad
 \norm{\Delta_z v_R}_p^p\byeq{eq:display-2}{=}R^{sp}\norm{\Delta_{z/R}\varphi}_p^p,\qquad
 [v_R]_{s,p}=[\varphi]_{s,p}\,.
\end{equation}

\begin{lemma}\label{lem:bump}
For every $R>0$ and every $z\in\R^N$ with $|z|\leqslant R$,
\begin{equation}\label{eq:bump}
 2^{1-p}\frac{|z|^p}{R^{p(1-s)}}\leqslant
 \norm{\Delta_z v_R}_p^p\leqslant
 \norm{\nabla\varphi}_p^p\frac{|z|^p}{R^{p(1-s)}}\,.
\end{equation}
\end{lemma}

\begin{figure}
\centering
\includegraphics{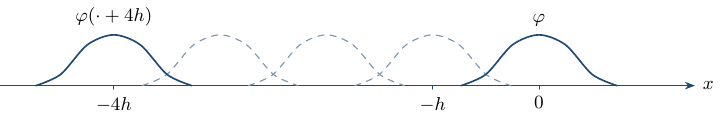}
\caption{Successive translations by $h$, shown schematically along the line through
$h$ for $|h|=0.3$. The two solid profiles have disjoint supports, hence
their difference has $L^p$ norm $2^{1/p}$. The dashed profiles mark the intermediate translates in the sum of
four one-step differences used in
Lemma~\ref{lem:bump}.}
\label{fig:telescope}
\end{figure}

\begin{proof}
The case $z=0$ is trivial. For $0<|z|\leqslant R$, set $h=z/R$; by~\eqref{eq:bump-scaling},
it suffices to prove
$2^{1-p}|h|^p\leqslant\norm{\Delta_h\varphi}_p^p\leqslant\norm{\nabla\varphi}_p^p|h|^p$.
The upper bound is~\eqref{eq:firstorder}. For the lower bound, let
$k=\lceil1/|h|\rceil$ be the smallest integer with $k\geqslant1/|h|$. Then
$|kh|\geqslant1$, so $\varphi$ and $\varphi(\cdot+kh)$ are supported in the
disjoint balls $B_{1/4}$ and $B_{1/4}(-kh)$, giving
$\norm{\Delta_{kh}\varphi}_p=2^{1/p}\norm{\varphi}_p=2^{1/p}$. Since
$|h|\leqslant1$, we also have $k\leqslant1/|h|+1\leqslant2/|h|$. Applying~\eqref{eq:general-telescope}
gives
\begin{equation}\label{eq:telescope}
 2^{1/p}=\norm{\Delta_{kh}\varphi}_p
 \byeq{eq:general-telescope}{\leqslant} k\norm{\Delta_h\varphi}_p
 \leqslant\frac{2}{|h|}\norm{\Delta_h\varphi}_p\,,
\end{equation}
and raising both sides to the power $p$ yields
$\norm{\Delta_h\varphi}_p^p\geqslant2^{1-p}|h|^p$
(see Figure~\ref{fig:telescope}).
\end{proof}

Integrating~\eqref{eq:bump} over $B_R$ against $\rho_\eps$ makes the
meaning of the ball condition~\eqref{cond:B} precise: up to the
fixed constants $2^{1-p}$ and $\norm{\nabla\varphi}_p^p$, the quotient
$R^{-p(1-s)}\int_{B_R}|z|^p\rho_\eps(z)\dd z$ is comparable to the energy
that $\F_\eps$ assigns to the bump $v_R$ through translations of length at
most $R$.

\section{Long translations and first-order tests}\label{sec:smooth}

A long translation separates a function from itself, so that
$\norm{\Delta_zu}_p^p$ approaches $2\norm{u}_p^p$. Under~\eqref{cond:E},
this determines the limit of the energy outside $B_R$ for every fixed
$R>0$. Subtracting that limit from~\eqref{eq:MSsmooth} isolates the
short translations in both MS criteria.

\begin{lemma}\label{lem:infinity}
Assume~\eqref{cond:E}. Then for every $u\in L^p(\R^N)$ and every $R>0$,
\begin{equation}\label{eq:tail}
 \lim_{\eps\downarrow0}\int_{|z|>R}
   \norm{\Delta_z u}_p^p\rho_\eps(z)\dd z=2\norm{u}_p^p\,.
\end{equation}
\end{lemma}

\begin{proof}
We first verify that
\begin{equation}\label{eq:translationinfinity}
 \lim_{|z|\to\infty}\norm{\Delta_z u}_p^p=2\norm{u}_p^p\,.
\end{equation}
If $v\in L^p(\R^N)$ has compact support, then $v$ and $v(\cdot+z)$ have
disjoint supports once $|z|$ exceeds the diameter of $\operatorname{supp}v$,
so $\norm{\Delta_z v}_p=2^{1/p}\norm{v}_p$. Given $\delta>0$, choose such a
$v$ with $\norm{u-v}_p\leqslant\delta$. By~\eqref{eq:translation-comparison},
$\big|\norm{\Delta_zu}_p-2^{1/p}\norm{u}_p\big|\leqslant(2+2^{1/p})\delta$
for all sufficiently large $|z|$, which proves~\eqref{eq:translationinfinity}.
It remains to integrate this limit. Fix $R>0$ and $\delta>0$.
Choose $S>R$ so that the difference between $\norm{\Delta_z u}_p^p$
and $2\norm{u}_p^p$ is at most $\delta$ for $|z|>S$.
On $R<|z|\leqslant S$ that difference is bounded by
$(2^p+2)\norm{u}_p^p$, and the mass tends to zero by~\eqref{eq:annulus-mass}.
On $|z|>S$ the mass tends to one. Hence
\begin{equation}\label{eq:tail-comparison-detail}
 \limsup_{\eps\downarrow0}\int_{|z|>R}
  \big|\norm{\Delta_z u}_p^p-2\norm{u}_p^p\big|\rho_\eps(z)\dd z
  \bytwo{eq:annulus-mass}{cond:E}{\leqslant}\delta\,.
\end{equation}
Let $\delta\downarrow0$ and use~\eqref{cond:E} once more at radius $R$.
\end{proof}

On smooth tests the global MS formula already determines both kernel
conditions. For sequences of kernels this implication is contained
in~\cite[Theorem~4.1]{LZ}, while our earlier characterization
\cite[Theorem~2.1 and Corollary~2.8]{DDGP} assumed both the global and
the local limits. Since the fractional necessity proofs rely on the
implication from smooth tests, we include the short proof: a bump and a
dilated copy of it have the same limit, but the dilated copy has
smaller short-range energy, and the difference of the two energies
bounds the local $p$-moment from below.

\begin{proposition}\label{thm:smooth}
The following assertions are equivalent.
\begin{enumerate}
\item[\textup{(i)}] Formula~\eqref{eq:MSsmooth} holds for every $u\in C_c^\infty(\R^N)$.
\item[\textup{(ii)}] Conditions~\eqref{cond:E} and~\eqref{cond:P} hold.
\item[\textup{(iii)}] Formula~\eqref{eq:MSsmooth} holds for every $u\in W^{1,p}(\R^N)$.
\end{enumerate}
In this case~\eqref{eq:autolocal} holds for every
$u\in W^{1,p}(\R^N)$ and every $R>0$.
\end{proposition}

\begin{proof}
The implication \textup{(iii)}$\Rightarrow$\textup{(i)} is immediate since
$C_c^\infty\subset W^{1,p}$. We prove \textup{(i)}$\Rightarrow$\textup{(ii)}
in two steps and then \textup{(ii)}$\Rightarrow$\textup{(iii)}.

\step{Step 1: the local $p$-moment}
Assume \textup{(i)} and fix $R>0$. Let $w(x)=R^{-N/p}\varphi(x/R)$, where
$\varphi$ is the bump from Section~\ref{sec:prelim}. Then $w\geqslant0$,
$\norm{w}_p=1$, $\operatorname{supp}w\subset B_{R/4}$, and $w=R^{-s}v_R$.
By Lemma~\ref{lem:bump},
\begin{equation}\label{eq:w-lower}
 \norm{\Delta_z w}_p^p\byeq{eq:bump}{\geqslant}c_R|z|^p
 \quad(|z|<R),\qquad c_R=2^{1-p}R^{-p}\,.
\end{equation}
For $|z|\geqslant R$, the supports of $w$ and $w(\cdot+z)$ are disjoint, so
$\norm{\Delta_z w}_p^p=2$.

Now define the dilated bump $\widetilde w(x)=t^{-N/p}w(x/t)$ for
$t\geqslant1$. Then $\norm{\widetilde w}_p=1$ and
$\norm{\nabla\widetilde w}_p=t^{-1}\norm{\nabla w}_p$; choose $t$ large
enough that $\norm{\nabla\widetilde w}_p^p\leqslant c_R/2$. By~\eqref{eq:firstorder},
$\norm{\Delta_z\widetilde w}_p^p\leqslant c_R|z|^p/2$
for $|z|<R$. Moreover, because $\widetilde w\geqslant0$ and
$|a-b|^p\leqslant a^p+b^p$ for $a,b\geqslant0$, we have
$\norm{\Delta_z\widetilde w}_p^p\leqslant2\norm{\widetilde w}_p^p=2$ for
every $z\in\R^N$. Combining the two regions gives
\begin{equation}\label{eq:display-3}
 \norm{\Delta_z w}_p^p-\norm{\Delta_z\widetilde w}_p^p\bytwo{eq:w-lower}{eq:firstorder}{\geqslant}
 \begin{cases}
  c_R|z|^p/2, & |z|<R,\\
  0, & |z|\geqslant R\,.
 \end{cases}
\end{equation}
By \textup{(i)}, both $\F_\eps(w)$ and $\F_\eps(\widetilde w)$ are finite
for small $\eps$ and converge to $2$. Integrating the inequality above
against $\rho_\eps$ yields
\begin{equation}\label{eq:comparison}
 0\leqslant\frac{c_R}{2}\int_{B_R}|z|^p\rho_\eps(z)\dd z
 \byeq{eq:display-3}{\leqslant} \F_\eps(w)-\F_\eps(\widetilde w)\byeq{eq:MSsmooth}{\longrightarrow}0\,.
\end{equation}
Since $R>0$ is arbitrary, \eqref{cond:P} holds.

\step{Step 2: the exterior mass}
With the same bump $w$ as in Step~1, we split $\F_\eps(w)$ at radius $R$:
\begin{equation}\label{eq:display-4}
 \F_\eps(w)\byeq{eq:F}{=}\int_{B_R}\norm{\Delta_z w}_p^p\rho_\eps(z)\dd z
 +2\int_{|z|\geqslant R}\rho_\eps(z)\dd z\,.
\end{equation}
By~\eqref{eq:firstorder} and~\eqref{eq:comparison}, the local term vanishes:
\begin{equation}\label{eq:test-moment-tail}
 \int_{B_R}\norm{\Delta_z w}_p^p\rho_\eps(z)\dd z
 \byeq{eq:firstorder}{\leqslant}\norm{\nabla w}_p^p\int_{B_R}|z|^p\rho_\eps(z)\dd z
 \byeq{eq:comparison}{\longrightarrow}0\,.
\end{equation}
Since $\F_\eps(w)\to2$, it follows that $\int_{|z|\geqslant R}\rho_\eps\to1$.
Because the sphere $\{|z|=R\}$ has Lebesgue measure zero and $R>0$ is
arbitrary, this establishes~\eqref{cond:E} and proves \textup{(ii)}.

\step{Step 3: sufficiency}
Assume \textup{(ii)} and let $u\in W^{1,p}(\R^N)$. For every $R>0$,
\begin{equation}\label{eq:smooth-local}
 \int_{B_R}\norm{\Delta_z u}_p^p\rho_\eps(z)\dd z
 \byeq{eq:firstorder}{\leqslant}\norm{\nabla u}_p^p\int_{B_R}|z|^p\rho_\eps(z)\dd z
 \byeq{cond:P}{\longrightarrow}0\,,
\end{equation}
which gives~\eqref{eq:autolocal}. Adding the exterior limit~\eqref{eq:tail}
proves \textup{(iii)}.
\end{proof}

\section{The MS formula on fractional Sobolev spaces}\label{sec:fractional}

With long translations handled by Lemma~\ref{lem:infinity}, the proof of
Theorem~\ref{thm:fractional} reduces to the energy near the origin. For
sufficiency we bound this energy by the short-range part of the
Gagliardo seminorm, which is small for each fixed function. For
necessity we build a single function out of bumps at the radii where
the ball condition fails.

\subsection{Energy on small balls}
\begin{figure}
\centering
\includegraphics{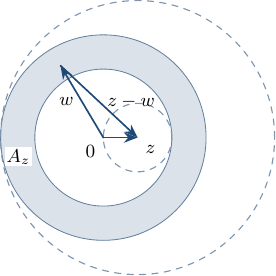}
\caption{The annular average in~\eqref{eq:bes-sampled-average}, used in
Lemma~\ref{lem:ball}, shown for $t=|z|$ in a plane.
The shaded annulus is $A_z=\{2|z|<|w|<3|z|\}$. Its points also lie
between the dashed circles of radii $|z|$ and $4|z|$ centered at $z$.
Thus both arrows in $z=w+(z-w)$ have lengths between $|z|$ and $4|z|$.}
\label{fig:averaging}
\end{figure}

The kernel may concentrate near a line, while the Gagliardo seminorm
averages over all directions. The estimate~\eqref{eq:bes-sampled-average}
resolves this difficulty. A translation of length at most $t$ can be
written as the sum of two translations whose lengths lie between $t$
and $4t$, and averaging over these decompositions bounds even the
largest difference at scale $t$ by an integral over a full annulus.
Figure~\ref{fig:averaging} shows the construction for $t=|z|$. On each
dyadic shell, the moment bound~\eqref{eq:single-ball-moment} below then
converts the kernel weight into the weight $|h|^{-N-sq}$ of the
seminorm.

\begin{lemma}\label{lem:ball}
Let $1\leqslant q<\infty$, $0<a\leqslant1$, and fix $\eps>0$.
Suppose that, for some $M<\infty$, the kernel satisfies
\begin{equation}\label{eq:single-ball-moment}
 \int_{B_t}|z|^q\rho_\eps(z)\dd z\leqslant M t^{q(1-s)}
 \qquad(0<t\leqslant a)\,.
\end{equation}
Then for every $u\in L^p(\R^N)$,
\begin{equation}\label{eq:localball}
 \int_{B_a}\norm{\Delta_z u}_p^q\rho_\eps(z)\dd z
 \leqslant C M
 \int_{B_{4a}}\frac{\norm{\Delta_h u}_p^q}{|h|^{N+sq}}\dd h\,.
\end{equation}
Here $C$ depends only on $N$ and $q$.
\end{lemma}

For $q=p$, the ball condition~\eqref{cond:B} supplies~\eqref{eq:single-ball-moment}
with the same $M$ for all
$0<\eps<\eps_0$, so the bound~\eqref{eq:localball} is then uniform in
$\eps$.

\begin{proof}
Split $B_a\setminus\{0\}$ into the shells $t/2\leqslant|z|<t$,
where $t=a, a/2, a/4,\ldots$. On each such shell
$1\leqslant(2|z|/t)^q$ and
$\norm{\Delta_z u}_p\leqslant\omega_p(u,t)$. Therefore
\begin{align}
 \int_{t/2\leqslant|z|<t}\norm{\Delta_z u}_p^q\rho_\eps(z)\dd z
 &\leqslant (2/t)^q\omega_p(u,t)^q
       \int_{B_t}|z|^q\rho_\eps(z)\dd z \label{eq:local-shell}\\
 &\byeq{eq:single-ball-moment}{\leqslant}
       2^q M t^{-sq}\omega_p(u,t)^q \label{eq:local-shell-moment}\\
 &\byeq{eq:bes-sampled-average}{\leqslant} 2^q C_{N,q}M
    \int_{t<|h|<4t}\frac{\norm{\Delta_h u}_p^q}{|h|^{N+sq}}\dd h\,.
    \label{eq:local-shell-average}
\end{align}
The annuli on the right lie in $B_{4a}$, and each point belongs to at
most two of them. Summing~\eqref{eq:local-shell-average} over the
shells proves~\eqref{eq:localball} with $C=2^{q+1}C_{N,q}$.
\end{proof}

\subsection{Proof of Theorem~\ref*{thm:fractional}}\label{proof:thm:fractional}
Lemma~\ref{lem:ball} controls the energy inside a small ball, and
Lemma~\ref{lem:infinity} supplies the exterior limit. For the converse,
Proposition~\ref{thm:smooth} forces the escape of mass, and the bump
estimate in Lemma~\ref{lem:bump} detects a failure of the ball bound.

\begin{proof}
\step{Step 1: sufficiency}
Assume~\eqref{cond:E} and~\eqref{cond:B}. Fix $u\in W^{s,p}(\R^N)$, $R>0$,
and $0<a<\min\{1,R\}$. On the annulus $\{a\leqslant|z|<R\}$ we have
$\norm{\Delta_z u}_p^p\leqslant2^p\norm{u}_p^p$, and the kernel mass tends
to zero by~\eqref{eq:annulus-mass}. On the inner ball $B_a$ we apply
Lemma~\ref{lem:ball}. Passing to the limit superior as $\eps\downarrow0$,
\begin{equation}\label{eq:frac-limsup}
 \limsup_{\eps\downarrow0}\int_{B_R}\norm{\Delta_z u}_p^p\rho_\eps(z)\dd z
 \bytwo{eq:annulus-mass}{eq:localball}{\leqslant} CM\int_{B_{4a}}\frac{\norm{\Delta_h u}_p^p}{|h|^{N+sp}}\dd h\,.
\end{equation}
Since $[u]_{s,p}<\infty$, the integrand on the right-hand side belongs to
$L^1(\R^N)$, so the integral over $B_{4a}$ vanishes as $a\downarrow0$. This
proves~\eqref{eq:autolocal}, and adding the exterior limit~\eqref{eq:tail}
from Lemma~\ref{lem:infinity} establishes~\eqref{eq:MSsmooth}.
To obtain the uniform bound~\eqref{eq:uniformF}, set $a=1$ in~\eqref{eq:localball}:
the energy on $B_1$ is at most $CM[u]_{s,p}^p$ for
all $0<\eps<\eps_0$. By~\eqref{cond:E}, there exists $\eps_1\in(0,\eps_0]$,
independent of $u$, such that $\int_{|z|\geqslant1}\rho_\eps\leqslant2$
for all $0<\eps<\eps_1$. For these $\eps$,
$\F_\eps(u)\leqslant CM[u]_{s,p}^p+2^{p+1}\norm{u}_p^p$, which gives~\eqref{eq:uniformF}.

\step{Step 2: necessity}
Assume~\eqref{eq:MSsmooth} holds on $W^{s,p}$. By~\eqref{eq:smooth-inclusion}
and Lemma~\ref{lem:bes-norms}, it then holds
on $C_c^\infty$, so Proposition~\ref{thm:smooth} gives~\eqref{cond:E}.
If~\eqref{cond:B} fails, the ball quotient is unbounded on every
parameter interval $0<\eps<\eta$, $\eta>0$. We can therefore choose
successively $\eps_k\downarrow0$ and $0<R_k\leqslant1$ such that
\begin{equation}\label{eq:largeball}
 R_k^{-p(1-s)}\int_{B_{R_k}}|z|^p\rho_{\eps_k}(z)\dd z
 \geqslant2^{k(p+1)}\qquad(k=1,2,\ldots)\,.
\end{equation}
By Lemma~\ref{lem:bump}, each bump $v_{R_k}$ has large energy at
$\eps=\eps_k$. To contradict~\eqref{eq:MSsmooth} for a \emph{single}
function, we place the $k$th bump at $4ke_1$ (where $e_1$ is the first
coordinate vector) with amplitude $2^{-k}$:
\begin{equation}\label{eq:sobolev-test}
 u(x)=\sum_{k=1}^\infty 2^{-k}v_{R_k}(x-4ke_1)\,.
\end{equation}
Since $R_k\leqslant1$, \eqref{eq:bump-scaling} implies that the $k$th
summand has $W^{s,p}$ norm at most $2^{-k}(1+[\varphi]_{s,p})$, so the
series converges in the Banach space $W^{s,p}(\R^N)$.

Now fix $|z|\leqslant1$. The $k$th summand is supported in
$B_{R_k/4}(4ke_1)\subset B_{1/4}(4ke_1)$, so its translation difference is
supported in $B_{5/4}(4ke_1)$. Because adjacent centers are four units
apart, these balls are pairwise disjoint (Figure~\ref{fig:separation}).
Hence the $p$th powers of the norms add for finite partial sums, and by
continuity of $\Delta_z$ on $L^p(\R^N)$ (from~\eqref{eq:translation-comparison})
the identity passes to the full series:
\begin{equation}\label{eq:disjoint-translation}
 \norm{\Delta_z u}_p^p
 =\sum_{j=1}^\infty2^{-jp}\norm{\Delta_z v_{R_j}}_p^p
 \geqslant2^{-kp}\norm{\Delta_z v_{R_k}}_p^p
 \qquad(|z|\leqslant1,\ k\geqslant1)\,.
\end{equation}

\begin{figure}
\centering
\includegraphics{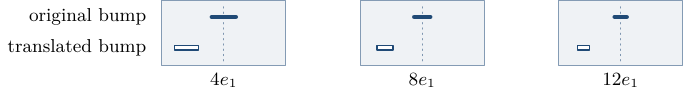}
\caption{Disjoint windows for the bumps in~\eqref{eq:sobolev-test}, projected
onto the first coordinate axis. Each lower interval is the corresponding
upper interval translated by $-z$, here $z=\tfrac34e_1$. For every
$|z|\leqslant1$, both supports stay inside the same window of length $5/2$.
The centers are four units apart, so the $p$th powers add in~\eqref{eq:disjoint-translation}.
}
\label{fig:separation}
\end{figure}

Integrating~\eqref{eq:disjoint-translation} over $B_{R_k}\subset B_1$ and
applying the lower bound in Lemma~\ref{lem:bump}, we obtain
\begin{equation}\label{eq:large-energy}
 \F_{\eps_k}(u)\bytwo{eq:disjoint-translation}{eq:bump}{\geqslant}
 2^{1-p-kp}R_k^{-p(1-s)}\int_{B_{R_k}}|z|^p\rho_{\eps_k}(z)\dd z
 \byeq{eq:largeball}{\geqslant}2^{k+1-p}\,.
\end{equation}
Thus $\F_{\eps_k}(u)\to\infty$, contradicting~\eqref{eq:MSsmooth} for $u$.
Hence~\eqref{cond:B} must hold.
\end{proof}

\begin{remark}\label{rem:local-bounded}
Only translations in $B_1$ entered~\eqref{eq:large-energy}.
Consequently, \eqref{cond:B} already follows if, for each $u\in W^{s,p}$,
the local energy restricted to $B_1$ remains bounded as $\eps\downarrow0$.
Conversely, \eqref{eq:localball} with $a=1$ bounds this local energy by
$CM[u]_{s,p}^p$ uniformly for $0<\eps<\eps_0$. Under the escape condition~\eqref{cond:E},
therefore, the Maz'ya--Shaposhnikova formula holds on
$W^{s,p}$ if and only if the local energies of $W^{s,p}$ functions remain
bounded.
\end{remark}
\section{The MS formula on Besov spaces}\label{sec:besov}

As in Section~\ref{sec:fractional}, Lemma~\ref{lem:infinity} handles
long translations, and the proof again concerns the local energy near
the origin. On the dyadic shell $2^{-j-1}<|z|\leqslant2^{-j}$, this
energy is at most the $p$th power of the translation size
$2^{js}\omega_p(u,2^{-j})$ times the ball quotient of~\eqref{cond:B} at
radius $2^{-j}$, up to a constant. Summing over $j$ pairs a sequence
determined by $u$ with a sequence determined by the kernel, and the
condition of Theorem~\ref{thm:besov} is what controls this pairing for
every $u\in B^s_{p,q}$. For $\eps>0$ and $j=0,1,\ldots$, we therefore
sample the ball quotient at the dyadic radii and set
\begin{equation}\label{eq:besov-balls}
 d_{\eps,j}=2^{jp(1-s)}\int_{B_{2^{-j}}}|z|^p\rho_\eps(z)\dd z\in[0,\infty]\,.
\end{equation}

\subsection{Dyadic ball moments}
The next lemma translates the conditions of Theorem~\ref{thm:besov}
into conditions on the sequence $(d_{\eps,j})_j$. One endpoint needs
care: the lower bound for the scale integral contains only
$d_{\eps,1},d_{\eps,2},\ldots$, and to control $d_{\eps,0}$ one also
needs the mass of the outer shell $1/2\leqslant |z|<1$, which the
escape condition supplies.

\begin{lemma}\label{lem:dyadic}
Write $\alpha=p(1-s)$ and $Q_\eps(R)=R^{-\alpha}\int_{B_R}|z|^p\rho_\eps$.
\begin{enumerate}
\item[\textup{(a)}] For every $j\geqslant0$ and $2^{-j-1}<R\leqslant2^{-j}$,
\begin{equation}\label{eq:dyadic-sample}
 2^{-\alpha}d_{\eps,j+1}
 \leqslant Q_\eps(R)\leqslant2^{\alpha}d_{\eps,j}\,.
\end{equation}
In particular, \eqref{cond:B} holds if and only if
$\sup_{0<\eps<\eps_0}\sup_{j\geqslant0}d_{\eps,j}<\infty$ for some
$\eps_0>0$.
\item[\textup{(b)}] For every $1\leqslant r<\infty$,
\begin{equation}\label{eq:scale-integral}
 (\log 2)\,2^{-r\alpha}\sum_{j=1}^\infty d_{\eps,j}^{\,r}
 \leqslant
 \int_0^1Q_\eps(R)^r\frac{\mathrm dR}{R}
 \leqslant
 (\log 2)\,2^{r\alpha}\sum_{j=0}^\infty d_{\eps,j}^{\,r}\,,
\end{equation}
and
\begin{equation}\label{eq:outer-scale}
 d_{\eps,0}\leqslant
 2^{-\alpha}d_{\eps,1}+\int_{1/2\leqslant|z|<1}\rho_\eps(z)\dd z\,.
\end{equation}
\item[\textup{(c)}] Assume~\eqref{cond:E} and let $p<q<\infty$. Then~\eqref{eq:besov-middle}
holds if and only if there exists $\eps_0>0$ such
that
\begin{equation}\label{eq:besov-series}
 \sup_{0<\eps<\eps_0}
 \left(\sum_{j=0}^\infty d_{\eps,j}^{\,q/(q-p)}\right)^{(q-p)/q}
 <\infty\,.
\end{equation}
\end{enumerate}
\end{lemma}

\begin{proof}
\textup{(a)} For $2^{-j-1}<R\leqslant2^{-j}$ we have
$B_{2^{-j-1}}\subset B_R\subset B_{2^{-j}}$ and
$2^{j\alpha}\leqslant R^{-\alpha}<2^{(j+1)\alpha}$. Consequently,
$Q_\eps(R)\geqslant2^{j\alpha}\int_{B_{2^{-j-1}}}|z|^p\rho_\eps=2^{-\alpha}d_{\eps,j+1}$
and
$Q_\eps(R)\leqslant2^{(j+1)\alpha}\int_{B_{2^{-j}}}|z|^p\rho_\eps=2^\alpha d_{\eps,j}$.
The equivalence for~\eqref{cond:B} follows immediately because
$d_{\eps,j}=Q_\eps(2^{-j})$.

\textup{(b)} Raising~\eqref{eq:dyadic-sample} to the power $r$, integrating
over each dyadic interval $(2^{-j-1},2^{-j}]$ against $\mathrm dR/R$ (which
assigns every interval weight $\log2$), and summing over $j\geqslant0$ yields~\eqref{eq:scale-integral}
after reindexing the lower sum. For~\eqref{eq:outer-scale},
split $B_1$ at radius $1/2$, observe that
$\int_{B_{1/2}}|z|^p\rho_\eps=2^{-\alpha}d_{\eps,1}$, and bound $|z|^p\leqslant1$
on $\{1/2\leqslant|z|<1\}$.

\textup{(c)} Set $r=q/(q-p)$. If~\eqref{eq:besov-series} holds, the upper
bound in~\eqref{eq:scale-integral} implies~\eqref{eq:besov-middle}.
Conversely, if~\eqref{eq:besov-middle} holds, the
lower bound in~\eqref{eq:scale-integral} bounds
$\sum_{j\geqslant1}d_{\eps,j}^r$ uniformly for $0<\eps<\eps_0$, and in
particular bounds $d_{\eps,1}$. By~\eqref{eq:annulus-mass}, the annular mass
in~\eqref{eq:outer-scale} is at most $1$ for all sufficiently small $\eps$,
so $d_{\eps,0}$ is uniformly bounded as well (after shrinking $\eps_0$ if
necessary).
\end{proof}

\subsection{Sufficiency}
For $1\leqslant q\leqslant p$, sufficiency reduces to
Theorem~\ref{thm:fractional} through the embedding
$B^s_{p,q}\subset W^{s,p}$. For $p<q<\infty$, we decompose the local
energy over dyadic annuli and pair the ball moments $d_{\eps,j}$ with
the modulus of continuity by H\"older's inequality. The finitely many
coarse scales vanish because each $d_{\eps,j}$ tends to zero, while
the fine scales are small uniformly in $\eps$ because the tail of the
Besov sequence of $u$ is small. For $q=\infty$, the bound
$\norm{\Delta_zu}_p\leqslant[u]_{B^s_{p,\infty}}|z|^s$ reduces the
local energy directly to the $sp$-moment.

\begin{lemma}\label{lem:ms-besov-suff}
Suppose~\eqref{cond:E} and the condition in Theorem~\ref{thm:besov}
for the given $q$ hold. Then~\eqref{cond:P} holds on every ball.
For every $u\in B^s_{p,q}$ the local energy vanishes as in~\eqref{eq:autolocal}
and the full energy has limit~\eqref{eq:MSsmooth}.
The estimate~\eqref{eq:besov-uniform} holds with a common constant
and threshold for all $u\in B^s_{p,q}$.
\end{lemma}

\begin{proof}
Assume~\eqref{cond:E} together with the condition corresponding to $q$. We
treat the three regimes separately and then assemble the conclusions.

\step{Step 1: $1\leqslant q\leqslant p$}
The sequence inequality $\|c\|_{\ell^p}\leqslant\|c\|_{\ell^q}$
in~\eqref{eq:besov-norm} gives the continuous inclusion
$B^s_{p,q}\subset B^s_{p,p}=W^{s,p}$ by Lemma~\ref{lem:bes-norms}.
Theorem~\ref{thm:fractional} therefore gives~\eqref{eq:MSsmooth},
\eqref{eq:autolocal}, and~\eqref{eq:uniformF} on
$W^{s,p}$, hence~\eqref{eq:besov-uniform} on $B^s_{p,q}$, while
Lemma~\ref{lem:split} gives~\eqref{cond:P}.
\step{Step 2: $p<q<\infty$}
By Lemma~\ref{lem:dyadic}\textup{(c)}, there exist $\eps_0>0$ and
$D<\infty$ such that $\norm{(d_{\eps,j})_j}_{\ell^{q/(q-p)}}\leqslant D$
for all $0<\eps<\eps_0$. In particular, $d_{\eps,j}\leqslant D$, so~\eqref{cond:B}
holds by Lemma~\ref{lem:dyadic}\textup{(a)}, and~\eqref{cond:P}
follows from Lemma~\ref{lem:split}. Consequently,
$d_{\eps,j}\to0$ as $\eps\downarrow0$ for each \emph{fixed} $j$.

Fix $u\in B^s_{p,q}$ and set $a_j=2^{js}\omega_p(u,2^{-j})$, so that
$(a_j)\in\ell^q$. On each annulus $\{2^{-j-1}<|z|\leqslant2^{-j}\}$ we have
$\norm{\Delta_z u}_p\leqslant\omega_p(u,2^{-j})$ and
$1\leqslant2^{(j+1)p}|z|^p$. Summing over $j\geqslant0$ covers
$B_1\setminus\{0\}$ and gives
\begin{equation}\label{eq:besov-upper}
 \int_{B_1}\norm{\Delta_z u}_p^p\rho_\eps(z)\dd z
 \byeq{eq:besov-balls}{\leqslant}
 \sum_{j\geqslant0}\omega_p(u,2^{-j})^p\,2^{(j+1)p}\,2^{-jp(1-s)}d_{\eps,j}
 =2^p\sum_{j\geqslant0}d_{\eps,j}\,a_j^p\,.
\end{equation}
Fix an integer $J\geqslant0$. The finite sum over $0\leqslant j\leqslant J$
vanishes as $\eps\downarrow0$ because each $d_{\eps,j}\to0$. For the tail
$j>J$, since $(a_j^p)\in\ell^{q/p}$ and $p/q+(q-p)/q=1$, H\"older's
inequality yields
\begin{equation}\label{eq:besov-holder}
 \sum_{j>J}d_{\eps,j}a_j^p
 \leqslant
 D\left(\sum_{j>J}a_j^q\right)^{p/q}
 \qquad(0<\eps<\eps_0)\,,
\end{equation}
which tends to zero as $J\to\infty$, uniformly in $\eps$. Taking first the
limit superior as $\eps\downarrow0$ and then letting $J\to\infty$ shows that
the left-hand side of~\eqref{eq:besov-upper} tends to zero. Applying
H\"older's inequality to the full sum in~\eqref{eq:besov-upper} also gives
$\int_{B_1}\norm{\Delta_zu}_p^p\rho_\eps\leqslant2^pD\norm{u}_{B^s_{p,q}}^p$
for all $0<\eps<\eps_0$.

\step{Step 3: $q=\infty$}
The supremum seminorm in~\eqref{bes-def} gives the estimate directly.
For each $u\in B^s_{p,\infty}$,
\begin{equation}\label{eq:besov-upper-end}
 \int_{B_1}\norm{\Delta_z u}_p^p\rho_\eps(z)\dd z
 \byeq{bes-def}{\leqslant}[u]_{B^s_{p,\infty}}^p
 \int_{B_1}|z|^{sp}\rho_\eps(z)\dd z
 \byeq{eq:besov-endpoint}{\longrightarrow}0\,.
\end{equation}
Lemma~\ref{lem:bes-norms} bounds the seminorm here by a constant times
$\norm{u}_{B^s_{p,\infty}}$.
Since $|z|^p\leqslant|z|^{sp}$ on $B_1$, \eqref{eq:besov-endpoint} implies~\eqref{cond:P}
on $B_1$, and on larger balls~\eqref{cond:P} follows from~\eqref{eq:annulus-mass}.

\step{Step 4: conclusion for $p<q\leqslant\infty$}
Steps~2 and~3 establish~\eqref{cond:P} and the vanishing of the local energy
on $B_1$. For $R<1$ the energy on $B_R$ is smaller; for $R>1$, the
contribution of $\{1\leqslant|z|<R\}$ is bounded by
$2^p\norm{u}_p^p\int_{1\leqslant|z|<R}\rho_\eps$, which vanishes by~\eqref{eq:annulus-mass}.
This proves~\eqref{eq:autolocal}, and adding the
exterior limit~\eqref{eq:tail} yields~\eqref{eq:MSsmooth}. Finally, for all
sufficiently small $\eps$, the energy on $B_1$ is bounded by a constant
times $\norm{u}_{B^s_{p,q}}^p$ (by Step~2, or by~\eqref{eq:besov-upper-end}
once the $sp$-moment is at most $1$), while the exterior energy on
$\{|z|\geqslant1\}$ is at most $2^{p+1}\norm{u}_p^p$ once
$\int_{|z|\geqslant1}\rho_\eps\leqslant2$. Combining the two gives~\eqref{eq:besov-uniform}.
\end{proof}

\subsection{Separated test functions}
To prove necessity, we need test functions in $B^s_{p,q}(\R^N)$ whose
amplitudes at different dyadic scales $2^{-j}$ can be prescribed
independently. The next lemma constructs such a family by placing
rescaled bumps at spatially separated centers. Its upper bound places
$U_c$ in $B^s_{p,q}$, and its lower bound shows that the local energy
of $U_c$ dominates the weighted sum $\sum_j |c_j|^p d_{\eps,j}$.

\begin{lemma}\label{lem:besov-tests}
Let $1\leqslant q\leqslant\infty$ and $c=(c_j)_{j\geqslant0}\in\ell^q$, and set
\begin{equation}\label{eq:besov-test}
 U_c(x)=\sum_{j\geqslant0}c_jv_{2^{-j}}(x-4je_1)\,.
\end{equation}
Then the series converges in $L^p(\R^N)$ and satisfies
$\norm{U_c}_{B^s_{p,q}}\leqslant C\norm{c}_{\ell^q}$ with $C$ depending only
on $s$, $p$, and $\varphi$. Moreover, for every $\eps>0$,
\begin{equation}\label{eq:besov-lower}
 \int_{B_1}\norm{\Delta_z U_c}_p^p\rho_\eps(z)\dd z
 \geqslant 2^{1-p}\sum_{j\geqslant0}|c_j|^p d_{\eps,j}\,,
\end{equation}
with the convention that terms with $c_j=0$ vanish.
\end{lemma}

\begin{proof}
\step{Step 1: membership in $B^s_{p,q}$}
By~\eqref{eq:bump-scaling}, the $j$th summand in~\eqref{eq:besov-test} has
$L^p$ norm $|c_j|2^{-js}\leqslant\norm{c}_{\ell^\infty}2^{-js}\leqslant\norm{c}_{\ell^q}2^{-js}$,
so the series converges absolutely in $L^p$ with
$\norm{U_c}_p\leqslant\norm{c}_{\ell^q}/(1-2^{-s})$. To estimate the modulus
of continuity, note that for a bump of radius $2^{-j}$ and a translation of
length at most $2^{-k}$, we may bound $\norm{\Delta_h v_{2^{-j}}}_p$ either
by $2\norm{v_{2^{-j}}}_p=2\cdot2^{-js}$ or, via~\eqref{eq:firstorder}, by
$2^{-k}\norm{\nabla v_{2^{-j}}}_p=2^{-k}2^{j(1-s)}\norm{\nabla\varphi}_p$:
\begin{equation}\label{eq:bump-modulus}
 \omega_p(v_{2^{-j}},2^{-k})
 \bytwo{eq:smooth-inclusion}{eq:bump-scaling}{\leqslant}
 2^{-js}\min\{2,\,2^{j-k}\norm{\nabla\varphi}_p\}\,.
\end{equation}
Applying the triangle inequality
$\norm{\Delta_hU_c}_p\leqslant\sum_j|c_j|\norm{\Delta_hv_{2^{-j}}}_p$ and
using the second bound in~\eqref{eq:bump-modulus} for $j\leqslant k$ and the
first for $j>k$, we obtain
\begin{equation}\label{eq:besov-convolution}
 2^{ks}\omega_p(U_c,2^{-k})
 \byeq{eq:bump-modulus}{\leqslant}
 \norm{\nabla\varphi}_p\sum_{m=0}^{k} 2^{-m(1-s)}|c_{k-m}|
 +2\sum_{m\geqslant1}2^{-ms}|c_{k+m}|\,.
\end{equation}
Extend $c$ by zero to negative indices. For each fixed $m$, the shifted
sequences $(c_{k-m})_{k\geqslant0}$ and $(c_{k+m})_{k\geqslant0}$ have
$\ell^q$ norm at most $\norm{c}_{\ell^q}$. Since $0<s<1$, both geometric
series $\sum_{m\geqslant0}2^{-m(1-s)}$ and $\sum_{m\geqslant1}2^{-ms}$
converge, so the triangle inequality in $\ell^q$ bounds the $\ell^q$ norm of
the left-hand side of~\eqref{eq:besov-convolution} by a constant times
$\norm{c}_{\ell^q}$.

\step{Step 2: the lower bound}
Fix $|z|\leqslant1$. The $j$th summand is supported in
$B_{2^{-j}/4}(4je_1)\subset B_{1/4}(4je_1)$, so its translation difference
is supported in $B_{5/4}(4je_1)$. Exactly as in Figure~\ref{fig:separation},
these balls are pairwise disjoint, and continuity of $\Delta_z$ on $L^p$
gives
\begin{equation}\label{eq:besov-disjoint}
 \norm{\Delta_z U_c}_p^p
 =\sum_{j\geqslant0}|c_j|^p\norm{\Delta_zv_{2^{-j}}}_p^p
 \qquad(|z|\leqslant1)\,.
\end{equation}
Integrating term by term via Tonelli's theorem, restricting the $j$th
integral to $B_{2^{-j}}\subset B_1$ (by nonnegativity), and applying the
lower bound of Lemma~\ref{lem:bump} with $R=2^{-j}$, we find
\begin{equation}\label{eq:besov-test-integrated}
 \int_{B_1}\norm{\Delta_z U_c}_p^p\rho_\eps(z)\dd z
 \byeq{eq:besov-disjoint}{\geqslant}
 \sum_{j\geqslant0}|c_j|^p
 \int_{B_{2^{-j}}}\norm{\Delta_zv_{2^{-j}}}_p^p\rho_\eps(z)\dd z
 \bytwo{eq:bump}{eq:besov-balls}{\geqslant}
 2^{1-p}\sum_{j\geqslant0}|c_j|^p d_{\eps,j}\,. \qedhere
\end{equation}
\end{proof}

\subsection{Necessity}
We now deduce the kernel conditions in Theorem~\ref{thm:besov} from the
separated tests $U_c$. For $q<\infty$, a diagonal argument gives a
bound on $\sum_j d_{\eps,j}|c_j|^p$ that is uniform in small $\eps$
and in finitely supported $c$ of $\ell^q$ norm at most one. Duality then yields a uniform bound
on $(d_{\eps,j})_j$ in $\ell^\infty$ for $q\leqslant p$, and in
$\ell^{q/(q-p)}$ for $p<q<\infty$. At $q=\infty$, a single test
function with constant coefficients $c_j\equiv1$ suffices.

\begin{lemma}\label{lem:ms-besov-nec}
If~\eqref{eq:MSsmooth} holds throughout $B^s_{p,q}$, then the
escape condition~\eqref{cond:E} holds. Moreover the kernels satisfy~\eqref{cond:B}
for $q\leqslant p$, \eqref{eq:besov-middle} for
$p<q<\infty$, and~\eqref{eq:besov-endpoint} for $q=\infty$.
\end{lemma}

\begin{proof}
Assume that~\eqref{eq:MSsmooth} holds for every $u\in B^s_{p,q}(\R^N)$.

\step{Step 1: reduction to the local energy}
By~\eqref{eq:smooth-inclusion}, $C_c^\infty\subset B^s_{p,1}\subset
B^s_{p,q}$. Proposition~\ref{thm:smooth} therefore gives~\eqref{cond:E}
and~\eqref{cond:P}. For each $u\in B^s_{p,q}$, both
$\F_\eps(u)$ and the exterior energy on $\{|z|\geqslant1\}$ (by
Lemma~\ref{lem:infinity}) converge to $2\norm{u}_p^p$; subtracting gives
\begin{equation}\label{eq:besov-vanish}
 \lim_{\eps\downarrow0}\int_{B_1}\norm{\Delta_z u}_p^p\rho_\eps(z)\dd z
 \bytwo{eq:MSsmooth}{eq:tail}{=}0
 \qquad\text{for every }u\in B^s_{p,q}\,.
\end{equation}

\step{Step 2: a uniform bound in the coefficients ($q<\infty$)}
Applying~\eqref{eq:besov-lower} and~\eqref{eq:besov-vanish} to
$U_c$ gives $\sum_jd_{\eps,j}|c_j|^p\to0$ for every fixed
$c\in\ell^q$. We need a bound with one constant and one threshold for
all finitely supported $c$. We claim that, for some $C<\infty$ and
$\eps_0>0$,
\begin{equation}\label{eq:besov-diagonal}
 \sum_j d_{\eps,j}|c_j|^p\leqslant C\norm{c}_{\ell^q}^p
 \qquad\text{for all finitely supported }c\text{ and all }0<\eps<\eps_0\,.
\end{equation}
If this fails, choose $\eps_k\downarrow0$ and finitely supported
$c^{(k)}\geqslant0$ of $\ell^q$ norm one for which
$\sum_j d_{\eps_k,j}(c_j^{(k)})^p>2^{k(p+1)}$.
Such a choice is possible by homogeneity, since only the absolute
values of the coefficients enter the sum. The single sequence
$c=\sum_{k\geqslant1}2^{-k}c^{(k)}$ has $\ell^q$ norm at most one,
and $c_j\geqslant2^{-k}c_j^{(k)}$ for every $j,k$. It follows that
\begin{equation}\label{eq:besov-contradiction}
 \int_{B_1}\norm{\Delta_z U_c}_p^p\rho_{\eps_k}(z)\dd z
 \byeq{eq:besov-lower}{\geqslant}
 2^{1-p-kp}\sum_j d_{\eps_k,j}\big(c^{(k)}_j\big)^p
 >2^{1-p+k}\,,
\end{equation}
contradicting~\eqref{eq:besov-vanish} for $u=U_c$. This proves~\eqref{eq:besov-diagonal}.

\step{Step 3: the regime $1\leqslant q\leqslant p$}
Testing~\eqref{eq:besov-diagonal} with the $j$th standard basis vector gives
$d_{\eps,j}\leqslant C$ for all $j\geqslant0$ and $0<\eps<\eps_0$, which is
equivalent to~\eqref{cond:B} by Lemma~\ref{lem:dyadic}\textup{(a)}.
This coordinate test recovers the entire condition in this range, since
\begin{equation}\label{eq:subcritical-coefficients}
 \sum_{j\geqslant0}d_{\eps,j}|c_j|^p
 \leqslant
 \big(\sup_j d_{\eps,j}\big)\|c\|_{\ell^p}^p
 \leqslant
 \big(\sup_j d_{\eps,j}\big)\|c\|_{\ell^q}^p\,,
\end{equation}
where the last inequality uses $q\leqslant p$.

\step{Step 4: the regime $p<q<\infty$}
Fix $0<\eps<\eps_0$ and an integer $J\geqslant0$, and define
$c_j=d_{\eps,j}^{1/(q-p)}$ for $0\leqslant j\leqslant J$ and $c_j=0$ for
$j>J$. Each $d_{\eps,j}$ is finite because~\eqref{eq:besov-diagonal}
applies to a single coordinate also when $q>p$. Since
$1+p/(q-p)=q/(q-p)$, substituting $c$ into~\eqref{eq:besov-diagonal} gives
\begin{equation}\label{eq:besov-dual}
 S_J:=\sum_{j=0}^J d_{\eps,j}^{q/(q-p)}
 \byeq{eq:besov-diagonal}{\leqslant}
 C\,S_J^{p/q}\,.
\end{equation}
Hence $S_J^{(q-p)/q}\leqslant C$ (trivially if $S_J=0$, and by dividing by
$S_J^{p/q}$ otherwise). Letting $J\to\infty$ yields~\eqref{eq:besov-series},
and Lemma~\ref{lem:dyadic}\textup{(c)} gives~\eqref{eq:besov-middle}.
\step{Step 5: the endpoint $q=\infty$}
Here a single test function suffices. Let $\mathbf1=(1,1,\ldots)\in\ell^\infty$
and consider $U_{\mathbf1}\in B^s_{p,\infty}$ from
Lemma~\ref{lem:besov-tests}. If $2^{-j-1}<|z|\leqslant2^{-j}$ for some
$j\geqslant0$, then the $j$th bump $v_{2^{-j}}$ is supported in a ball of
radius $2^{-j}/4$, whereas $|z|>2^{-j-1}$ is strictly greater than twice
that radius; thus $v_{2^{-j}}$ and its translate by $z$ have disjoint
supports. By~\eqref{eq:besov-disjoint} and~\eqref{eq:bump-scaling},
\begin{equation}\label{eq:besov-endpoint-lower}
 \norm{\Delta_z U_{\mathbf1}}_p^p
 \byeq{eq:besov-disjoint}{\geqslant}\norm{\Delta_zv_{2^{-j}}}_p^p
 \byeq{eq:bump-scaling}{=}2\cdot2^{-jsp}\geqslant2|z|^{sp}\,.
\end{equation}
Since the dyadic annuli cover $B_1\setminus\{0\}$, integrating~\eqref{eq:besov-endpoint-lower}
against $\rho_\eps$ and applying~\eqref{eq:besov-vanish}
to $u=U_{\mathbf1}$ yields
\begin{equation}\label{eq:endpoint-test-moment}
 0\leqslant\int_{B_1}|z|^{sp}\rho_\eps(z)\dd z
 \byeq{eq:besov-endpoint-lower}{\leqslant}
 \tfrac12\int_{B_1}\norm{\Delta_z U_{\mathbf1}}_p^p\rho_\eps(z)\dd z
 \byeq{eq:besov-vanish}{\longrightarrow}0\,,
\end{equation}
which establishes~\eqref{eq:besov-endpoint}.
\end{proof}

\subsection{Proof of Theorem~\ref*{thm:besov}}\label{proof:thm:besov}
For sufficiency, Lemma~\ref{lem:dyadic} expresses the ball conditions
in terms of the dyadic moments used in Lemma~\ref{lem:ms-besov-suff}.
For necessity, the separated functions of Lemma~\ref{lem:besov-tests}
read off those same moments in Lemma~\ref{lem:ms-besov-nec}.

\begin{proof}
Lemma~\ref{lem:ms-besov-nec} proves necessity in parts (i)--(iii).
Lemma~\ref{lem:ms-besov-suff} proves the converse in each part,
the vanishing moment~\eqref{cond:P}, the local limit~\eqref{eq:autolocal}
at every radius and the uniform estimate~\eqref{eq:besov-uniform}.
\end{proof}

\section{Normalized kernels and divergent moments}
\label{sec:examples}

Theorem~\ref{thm:fractional} clarifies the role of the normalization in
our earlier work~\cite{DDGP}. When a kernel satisfies the weighted
normalization~\eqref{eq:oldnorm} together with the escape condition~\eqref{cond:E},
subtracting the exterior mass on $\{|z|\geqslant1\}$
from the total weighted mass forces the local $sp$-moment on $B_1$ to
vanish, and the ball condition follows.

\begin{corollary}\label{cor:A}
Assume~\eqref{eq:oldnorm}. Then~\eqref{eq:MSsmooth} holds for every
$u\in W^{s,p}(\R^N)$ if and only if~\eqref{cond:E} holds. In this case,
$\int_{B_R}|z|^{sp}\rho_\eps(z)\dd z\to0$ for every $R>0$.
\end{corollary}

\begin{proof}
Necessity of~\eqref{cond:E} follows from Theorem~\ref{thm:fractional}.
Conversely, assume~\eqref{cond:E}. Since $\min\{1,|z|^{sp}\}$ equals
$|z|^{sp}$ on $B_1$ and $1$ outside $B_1$, subtracting the exterior mass on
$\{|z|\geqslant1\}$ from~\eqref{eq:oldnorm} shows that
$\int_{B_1}|z|^{sp}\rho_\eps\to0$ (as noted in~\cite[Section~3.2,
Lemma~3.3]{DDGP}). For $0<R\leqslant1$ we have
$(|z|/R)^{p(1-s)}\leqslant1$ on $B_R$, whence
\begin{equation}\label{eq:normalized-ball}
 R^{-p(1-s)}\int_{B_R}|z|^p\rho_\eps(z)\dd z
 =\int_{B_R}\Big(\frac{|z|}{R}\Big)^{p(1-s)}|z|^{sp}\rho_\eps(z)\dd z
 \leqslant\int_{B_1}|z|^{sp}\rho_\eps(z)\dd z
 \bytwo{eq:oldnorm}{cond:E}{\longrightarrow}0\,.
\end{equation}
Thus~\eqref{cond:B} holds, and Theorem~\ref{thm:fractional} gives~\eqref{eq:MSsmooth}
on $W^{s,p}$. For $R>1$, the remaining $sp$-moment on
$\{1\leqslant|z|<R\}$ is at most $R^{sp}\int_{1\leqslant|z|<R}\rho_\eps\to0$
by~\eqref{eq:annulus-mass}.
\end{proof}

The same subtraction gives the Besov endpoint as well. Under~\eqref{eq:oldnorm}
and~\eqref{cond:E}, condition~\eqref{eq:besov-endpoint}
holds. Theorem~\ref{thm:besov}(iii) yields
the formula on $B^s_{p,\infty}$ and hence on every $B^s_{p,q}$.

For probability kernels, the same subtraction forces the unweighted mass of
every ball to vanish, so no regularity of $u$ beyond $L^p$ is needed.

\begin{corollary}\label{cor:prob}
Suppose $\int_{\R^N}\rho_\eps(z)\dd z=1$ for all sufficiently small $\eps$.
Then~\eqref{cond:E}, validity of~\eqref{eq:MSsmooth} on $C_c^\infty(\R^N)$,
and validity of~\eqref{eq:MSsmooth} on all of $L^p(\R^N)$ are equivalent.
\end{corollary}

\begin{proof}
Validity on $L^p$ implies validity on $C_c^\infty$, which implies~\eqref{cond:E}
by Proposition~\ref{thm:smooth} (see also
\cite[Corollary~2.5]{DDGP}). Conversely, assume~\eqref{cond:E}. By the unit
total mass, $\int_{B_R}\rho_\eps\to0$ for every $R>0$. Since
$\norm{\Delta_z u}_p^p\leqslant2^p\norm{u}_p^p$, the energy on $B_R$
vanishes for every $u\in L^p(\R^N)$, and Lemma~\ref{lem:infinity} yields~\eqref{eq:MSsmooth}.
\end{proof}

\begin{figure}
\centering
\includegraphics{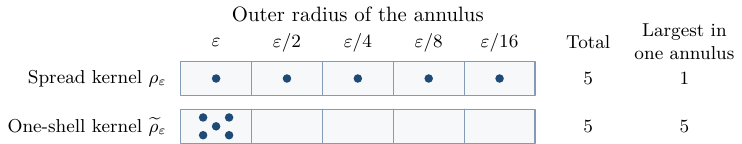}
\caption{Each dot represents $|\mathbb S^{N-1}|\log2$ of $sp$-moment in
Example~\ref{ex:divergent}. A column with outer radius $r$ covers
$r/2<|z|\leqslant r$. Here $\eps=2^{-5}$. For $\eps=2^{-L}$ with integer
$L\geqslant3$, both totals are $L$ units. The largest entry stays at one
unit for $\rho_\eps$ and equals $L$ units for $\widetilde\rho_\eps$.
The ball condition~\eqref{cond:B} is equivalent to a common bound on
all dyadic annular $sp$-moments in $B_1$ for all small $\eps$
(Remark~\ref{rem:dyadic}).}
\label{fig:scales}
\end{figure}

For kernels of unrestricted total mass, the local $sp$-moment alone does
not decide whether the MS formula holds on $W^{s,p}$. The two kernels in
Example~\ref{ex:divergent} have the same unit of mass escaping to
infinity and the same logarithmically divergent $sp$-moment on each
fixed ball centered at the origin, yet the formula holds on $W^{s,p}$
for the first and fails for the second. Figure~\ref{fig:scales} shows
how they distribute that moment among annuli: the first spreads it over
many scales, the second concentrates it on one.

\begin{example}\label{ex:divergent}
Both families are built from the weight $|z|^{-N-sp}$, whose $p$-moment on
$B_R$ scales like $R^{p(1-s)}$ (so any truncation of it satisfies~\eqref{cond:B}),
while its $sp$-moment on an annulus scales like the
logarithm of the ratio of the outer and inner radii.

Choose a nonnegative $\psi\in C_c^\infty(B_1)$ with $\int_{\R^N}\psi=1$, and
write $\mathbf 1_E$ for the indicator of a set $E$. For $0<\eps<1/4$, set
\begin{equation}\label{eq:example}
 \rho_\eps(z)=\psi(z-\eps^{-1}e_1)
       +|z|^{-N-sp}\mathbf 1_{\{\eps^2<|z|<\eps\}}\,.
\end{equation}
The first term is supported in $\{|z|>\eps^{-1}-1>3\}$ and the second in
$B_\eps$. For any fixed $R>0$, the first term eventually lies outside $B_R$
and the second inside $B_R$, so~\eqref{cond:E} holds. For $0<R\leqslant1$,
only the second term meets $B_R$, and polar coordinates give
\begin{equation}\label{eq:example-upper}
 \int_{B_R}|z|^p\rho_\eps(z)\dd z
 \byeq{eq:example}{\leqslant} |\mathbb S^{N-1}|\int_0^R t^{p(1-s)-1}\dd t
 =\frac{|\mathbb S^{N-1}|}{p(1-s)}R^{p(1-s)}\,.
\end{equation}
Hence~\eqref{cond:B} holds, and Theorem~\ref{thm:fractional} ensures that~\eqref{eq:MSsmooth}
and~\eqref{eq:autolocal} hold for every
$u\in W^{s,p}(\R^N)$. Yet for every fixed $R>0$ and all sufficiently small
$\eps$ (with $\eps<\min\{R,1/4\}$ and $\eps^{-1}-1\geqslant R$),
\begin{equation}\label{eq:divergentmoment}
 \int_{B_R}|z|^{sp}\rho_\eps(z)\dd z
 \byeq{eq:example}{=}|\mathbb S^{N-1}|\int_{\eps^2}^{\eps}\frac{\dd t}{t}
 =|\mathbb S^{N-1}|\log(1/\eps)\longrightarrow\infty\,.
\end{equation}
Replacing the indicator by a smooth radial cutoff taking values in $[0,1]$,
supported in $\{\eps^2<|z|<\eps\}$ and equal to $1$ on
$\{2\eps^2\leqslant|z|\leqslant\eps/2\}$, yields smooth kernels with the
same properties: \eqref{eq:example-upper} still holds, and the $sp$-moment
is at least $|\mathbb S^{N-1}|\log(1/(4\eps))$.

Now keep the escaping bump $\psi(z-\eps^{-1}e_1)$ in~\eqref{eq:example} and
replace the second term by
\begin{equation}\label{eq:thin-shell}
 \frac{\log(1/\eps)}{\log 2}\,|z|^{-N-sp}
           \mathbf 1_{\{\eps/2<|z|<\eps\}}\,,
\end{equation}
calling the resulting kernel $\widetilde\rho_\eps$.
Figure~\ref{fig:scales} compares the two kernels at $\eps=2^{-L}$ for an
integer $L\geqslant3$. The interval of radii $(\eps^2,\eps)$ spans $L$
dyadic annuli. For $\rho_\eps$ each of them contributes one unit
$|\mathbb S^{N-1}|\log2$ of $sp$-moment, since the integral of
$\dd t/t$ over a dyadic interval is $\log2$. For $\widetilde\rho_\eps$
all $L$ units lie in the outermost annulus.

On $B_\eps$ the quotient in~\eqref{cond:B} weights the $sp$-moment at
$z$ by $(|z|/\eps)^{p(1-s)}$. For the spread kernel $\rho_\eps$, the
$L$ annuli therefore contribute at most
$1,2^{-p(1-s)},2^{-2p(1-s)},\ldots$ units, a bounded geometric sum. For
the one-shell kernel $\widetilde\rho_\eps$, all $L$ units carry weight
at least $2^{-p(1-s)}$, and the quotient grows like $L$.

We now verify this for arbitrary $0<\eps<1/4$. Since
$\int_{\eps/2}^\eps\dd t/t=\log2$, the $sp$-moment of
$\widetilde\rho_\eps$ on each fixed $B_R$ still equals~\eqref{eq:divergentmoment}
for small $\eps$. On the thin annulus $\{\eps/2<|z|<\eps\}$, however,
$|z|^p=|z|^{p(1-s)}|z|^{sp}$ with $|z|^{p(1-s)}$ comparable to
$\eps^{p(1-s)}$, giving
\begin{equation}\label{eq:shell-quotient}
 2^{-p(1-s)}|\mathbb S^{N-1}|\log(1/\eps)
 \leqslant
 \frac{1}{\eps^{p(1-s)}}\int_{B_\eps}|z|^p\widetilde\rho_\eps(z)\dd z
 \leqslant
 |\mathbb S^{N-1}|\log(1/\eps)\,.
\end{equation}
Multiplying the upper bound by $\eps^{p(1-s)}$ shows that the local
$p$-moment of $\widetilde\rho_\eps$ vanishes on every fixed ball, so~\eqref{cond:E}
and~\eqref{cond:P} both hold. By Proposition~\ref{thm:smooth},
\eqref{eq:MSsmooth} holds for every $u\in W^{1,p}(\R^N)$. On the other hand,
the lower bound in~\eqref{eq:shell-quotient} shows that the ball quotient in~\eqref{cond:B}
blows up at the moving radius $R=\eps$, so~\eqref{cond:B}
fails. By Step~2 of the proof of Theorem~\ref{thm:fractional}, there
exist a single function $u\in W^{s,p}(\R^N)$ and a sequence
$\eps_k\downarrow0$ such that the energies computed with
$\widetilde\rho_{\eps_k}$ tend to infinity. Each of these energies is
finite, since $\widetilde\rho_{\eps_k}\in L^1$ and
$\norm{\Delta_z u}_p\leqslant2\norm{u}_p$.
\end{example}

\section{Sharpness across the Besov scale}\label{sec:besov-examples}

In Theorem~\ref{thm:besov}, the local kernel conditions coincide for
$1\leqslant q\leqslant p$ and become progressively stronger as $q$
increases from $p$ to $\infty$. To show that every threshold is sharp,
we first reformulate the conditions of Theorem~\ref{thm:besov} in terms
of the dyadic annular $sp$-moments, and then construct block kernels
whose annular moments form a block of prescribed height and length.
The height controls the $\ell^\infty$ norm, the product of height and
length the $\ell^1$ norm, and intermediate norms interpolate between
the two.

\begin{remark}\label{rem:dyadic}
Set $\alpha=p(1-s)>0$ and define the dyadic annular $sp$-moments
\begin{equation}\label{eq:besov-shell}
 m_{\eps,j}=\int_{2^{-j-1}<|z|\leqslant2^{-j}}
                |z|^{sp}\rho_\eps(z)\dd z\qquad(j\geqslant0)\,.
\end{equation}
On the $k$th annulus, the factor $|z|^\alpha$ in $|z|^p=|z|^{sp}|z|^\alpha$
lies between $2^{-(k+1)\alpha}$ and $2^{-k\alpha}$. Retaining only the $j$th
annulus gives the lower bound, and summing over all annuli $k\geqslant j$
inside $B_{2^{-j}}$ gives the upper bound in
\begin{equation}\label{eq:besov-shell-point}
 2^{-\alpha}m_{\eps,j}
 \leqslant d_{\eps,j}
 \leqslant
 \sum_{k=j}^\infty2^{-(k-j)\alpha}m_{\eps,k}\,.
\end{equation}
Writing $k=j+l$, each shifted sequence $(m_{\eps,j+l})_{j\geqslant0}$ has
$\ell^r$ norm at most $\|(m_{\eps,j})_j\|_{\ell^r}$, so the triangle
inequality sums the geometric weights $2^{-l\alpha}$. For every
$1\leqslant r\leqslant\infty$ (with values in $[0,\infty]$),
\begin{equation}\label{eq:besov-shell-norm}
 2^{-\alpha}\|(m_{\eps,j})_j\|_{\ell^r}
 \byeq{eq:besov-shell-point}{\leqslant}\|(d_{\eps,j})_j\|_{\ell^r}
 \byeq{eq:besov-shell-point}{\leqslant}
 \frac{\|(m_{\eps,j})_j\|_{\ell^r}}{1-2^{-\alpha}}\,.
\end{equation}
These inequalities hold without assuming~\eqref{cond:E}. Combined with
Lemma~\ref{lem:dyadic}, they yield the annular characterizations summarized in
Table~\ref{tab:regimes}:
\begin{itemize}
\item For $1\leqslant q\leqslant p$ ($r=\infty$): the ball condition~\eqref{cond:B}
is equivalent to the existence of $\eps_0>0$ such that
\begin{equation}\label{cond:D}
 \sup_{0<\eps<\eps_0}\;\sup_{j\geqslant0}
 \int_{2^{-j-1}<|z|\leqslant2^{-j}}|z|^{sp}\rho_\eps(z)\dd z<\infty\,,
\end{equation}
with the explicit two-sided comparison
\begin{equation}\label{eq:continuous-shell-bounds}
 2^{-\alpha}\sup_j m_{\eps,j}
 \byeq{eq:besov-shell-point}{\leqslant}
 \sup_{0<R\leqslant1}\frac{1}{R^\alpha}\int_{B_R}|z|^p\rho_\eps(z)\dd z
 \bytwo{eq:dyadic-sample}{eq:besov-shell-norm}{\leqslant}
 \frac{2^\alpha}{1-2^{-\alpha}}\sup_j m_{\eps,j}\,.
\end{equation}
\item For $p<q<\infty$ ($r=q/(q-p)$): under~\eqref{cond:E}, condition~\eqref{eq:besov-middle}
is equivalent to a uniform bound on
$\|(m_{\eps,j})_j\|_{\ell^{q/(q-p)}}$ for small $\eps$.
\item For $q=\infty$ ($r=1$): since
$\sum_{j\geqslant0}m_{\eps,j}=\int_{B_1}|z|^{sp}\rho_\eps$, condition~\eqref{eq:besov-endpoint}
states that $(m_{\eps,j})_j$, or equivalently
$(d_{\eps,j})_j$, converges to $0$ in $\ell^1$.
\end{itemize}
\end{remark}

\subsection{Block kernels}
Keep the unit-mass bump $\psi$ from Example~\ref{ex:divergent} and fix a
nonnegative $\eta\in C_c^\infty(\{1/2<|z|<1\})$ normalized so that
$\int_{\R^N}|z|^{sp}\eta(z)\dd z=1$. For each integer $n\geqslant2$, choose an integer block length
$M_n\geqslant1$ and an amplitude $a_n>0$. Define
\begin{equation}\label{eq:besov-block}
 \rho_n(z)=\psi(z-ne_1)+a_n\sum_{j=n}^{n+M_n-1}
                   2^{j(N+sp)}\eta(2^jz)\,.
\end{equation}
Setting $\rho_\eps=\rho_{\lfloor1/\eps\rfloor}$ produces a family indexed by
small $\eps$, for which limits and suprema as $\eps\downarrow0$ reduce to
limits and suprema as $n\to\infty$. The $j$th term of the sum is supported
in the open annulus $\{2^{-j-1}<|z|<2^{-j}\}$. For any fixed $R>0$, the
first term eventually lies outside $B_R$ and the sum inside $B_R$, so~\eqref{cond:E}
holds. Changing variables $y=2^jz$ shows that the annular
moments are simply a block of height $a_n$ and length $M_n$:
\begin{equation}\label{eq:besov-block-shell}
 m_{n,k}:=\int_{2^{-k-1}<|z|\leqslant2^{-k}}|z|^{sp}\rho_n(z)\dd z
 \byeq{eq:besov-block}{=}
 \begin{cases}
 a_n,& n\leqslant k<n+M_n,\\
 0,& \text{otherwise}\,.
 \end{cases}
\end{equation}
The height $a_n$ is the largest annular moment, while the total moment is
$M_n a_n$. More generally the $\ell^r$ norm of the block is
$M_n^{1/r}a_n$ for $1\leqslant r<\infty$. These are the quantities
that enter the three conditions in Remark~\ref{rem:dyadic}.

Since $|z|^{p(1-s)}\leqslant2^{-kp(1-s)}$ on the $k$th annulus and
$\psi(\cdot-ne_1)$ is disjoint from $B_1$,
\begin{equation}\label{eq:block-pmoment}
 \int_{B_1}|z|^p\rho_n(z)\dd z
 \byeq{eq:besov-block-shell}{\leqslant}
 a_n\sum_{k\geqslant n}2^{-kp(1-s)}\longrightarrow0
 \qquad\text{whenever }\sup_n a_n<\infty\,.
\end{equation}
For any fixed $R>1$, the kernel vanishes on $\{1\leqslant|z|<R\}$ once
$n>R+1$. Hence~\eqref{cond:P} holds whenever $\sup_n a_n<\infty$. In every
case below, Proposition~\ref{thm:smooth} therefore guarantees~\eqref{eq:MSsmooth}
on $W^{1,p}(\R^N)$, and the kernels differ solely in the
Besov spaces $B^s_{p,q}(\R^N)$ on which the formula holds.

\begin{example}\label{ex:besov-strict}
Take $M_n=n$, so that the nonzero annular moments in~\eqref{eq:besov-block-shell}
are the $n$ values $m_{n,k}=a_n$ for
$n\leqslant k<2n$. Their $\ell^r$ norm is $a_n n^{1/r}$ for
$1\leqslant r<\infty$, their supremum is $a_n$, and their sum is $n a_n$.
For each finite $r\geqslant1$, \eqref{eq:besov-shell-norm} bounds
the $\ell^r$ norm of the ball samples by a constant times
$a_n n^{1/r}$. Conversely, \eqref{eq:besov-shell-point} bounds each
of the $n$ samples with $n\leqslant k<2n$ below by
$2^{-p(1-s)}a_n$. Since the entire block lies among the indices
$k\geqslant1$, both bounds in~\eqref{eq:scale-integral} apply and
the scale integral is comparable to $n a_n^r$, uniformly in $n$.
Theorem~\ref{thm:besov} now yields the exact validity range in $q$:
\begin{enumerate}
\item[\textup{(a)}] \emph{Threshold $q_0=p$:} choose $a_n=1$. Then
$\sup_k m_{n,k}=1$, so~\eqref{cond:D} holds, whereas for $p<q<\infty$ the
scale integral~\eqref{eq:besov-middle} is of order $n$ and the $sp$-moment
on $B_1$ equals $n$. Thus~\eqref{eq:MSsmooth} holds on $B^s_{p,q}$ if and
only if $1\leqslant q\leqslant p$.
\item[\textup{(b)}] \emph{Threshold $q_0\in(p,\infty)$:} choose
$a_n=n^{-(1-p/q_0)}$. For $p<q<\infty$ the relevant norm is
$a_n n^{(q-p)/q}=n^{p/q_0-p/q}$, which stays bounded precisely when
$q\leqslant q_0$. For $q\leqslant p$ we have $\sup_k m_{n,k}=a_n\leqslant1$,
while the $sp$-moment $na_n=n^{p/q_0}$ diverges. Thus~\eqref{eq:MSsmooth}
holds on $B^s_{p,q}$ if and only if $1\leqslant q\leqslant q_0$.
\item[\textup{(c)}] \emph{Endpoint $q=\infty$:} choose $a_n=1/n$. Then
$a_n n^{1/r}\leqslant1$ for every $r\geqslant1$, so~\eqref{eq:MSsmooth}
holds on $B^s_{p,q}$ for all finite $q$, while the $sp$-moment on $B_1$
equals $1$ for every $n$, so the formula fails on $B^s_{p,\infty}$. By
contrast, choosing $a_n=n^{-2}$ makes the $sp$-moment equal $1/n\to0$, so~\eqref{eq:MSsmooth}
holds for every $1\leqslant q\leqslant\infty$.
\end{enumerate}
By Theorem~\ref{thm:besov}, failure at any index $q$ means that~\eqref{eq:MSsmooth}
fails for at least one fixed function in $B^s_{p,q}$.
\end{example}

Finally, taking an infinite block produces kernels whose local $sp$-moment
is identically $+\infty$, yet for which~\eqref{eq:MSsmooth} still holds on
$W^{s,p}$ and on every $B^s_{p,q}$ with $q\leqslant p$.

\begin{example}\label{ex:besov-infinite}
In~\eqref{eq:besov-block}, set $a_n=1$ and sum over all $j\geqslant n$. The
resulting kernel $\rho_n$ is measurable, and on every set $\{|z|>\delta\}$
only finitely many terms are nonzero. Each annular moment with
$k\geqslant n$ equals $1$, so
\begin{equation}\label{eq:besov-infinite}
 \int_{B_1}|z|^{sp}\rho_n(z)\dd z
 \byeq{eq:besov-block-shell}{=}\sum_{k=n}^\infty1=+\infty\,.
\end{equation}
Nevertheless, $\sup_k m_{n,k}=1$, so~\eqref{cond:D}, and hence the ball
condition~\eqref{cond:B}, holds uniformly in $n$, while~\eqref{eq:block-pmoment}
with $a_n=1$ gives~\eqref{cond:P}. By
Theorem~\ref{thm:besov}, for every $1\leqslant q\leqslant p$ and every
$u\in B^s_{p,q}(\R^N)$, the energies $\F_\eps(u)$ of the family
$\rho_\eps=\rho_{\lfloor1/\eps\rfloor}$ are finite for small $\eps$ and
converge to $2\norm{u}_p^p$.
\end{example}

\section{The fixed-order formula for finite exponents}
\label{sec:fixed}

We prove Theorem~\ref{bes-main} for all finite $q$ at once. Fix
$0<s<1$ and $1\leqslant p,q<\infty$. In this section the spatial norm
is always $L^p$ and each translation is weighted by the $q$th power of
its difference norm. Write $\dd\mu(z)=|z|^{-N-sq}\dd z$ for the target
measure on the punctured space. Symmetrization in~\eqref{eq:fixed-even}
changes no energy, for any $\eps$, so all three tests can be performed
on $\mu_\eps$.

The sufficiency proof splits the energy into three ranges of
translations. On a bounded annulus away from the origin, the integrand
$z\mapsto\norm{\Delta_zu}_p^q$ is continuous, and the vague convergence~\eqref{bes-vague}
applies. Near the origin, the ball bound and
Lemma~\ref{lem:ball} bound the energy by a small part of the seminorm.
Near infinity the integrand is bounded, and~\eqref{bes-tail} makes the
remaining mass small. The converse uses three kinds of test functions,
one for each condition.

\subsection{Convergence on annuli and exterior sets}
\begin{lemma}\label{lem:annuli-tails}
Assume~\eqref{bes-vague}. For every $0<a<b<\infty$ and every bounded
continuous function $g$ on $\R^N\setminus\{0\}$,
$\int_{a<|z|<b}g\dd\mu_\eps\to\int_{a<|z|<b}g\dd\mu$ as
$\eps\downarrow0$. If~\eqref{bes-tail} also holds, then
\begin{equation}\label{eq:fixed-tails}
 \lim_{\eps\downarrow0}\mu_\eps(\{|z|>L\})
 =\mu(\{|z|>L\})
 =\frac{|\mathbb S^{N-1}|}{sq}L^{-sq}
 \qquad(L>0)\,.
\end{equation}
\end{lemma}

\begin{proof}
First let $g\geqslant0$. Sandwich the indicator of the annulus
$a<|z|<b$ between two continuous radial cutoffs supported in a compact
subset of $\R^N\setminus\{0\}$. By~\eqref{bes-vague}, the integrals of
$g$ times either cutoff converge to the corresponding integrals
against $\mu$. Since spheres are $\mu$-null, the difference of these
two limits tends to zero as the width of the boundary layers of the
cutoffs tends to zero. Splitting a general $g$ into its positive and
negative parts gives the first claim. Spheres have zero mass for every
$\mu_\eps$ as well, since these measures have Lebesgue densities.

For the second claim, subtract the mass of $1<|z|<L$ from the mass
outside $B_1$ if $L>1$, or add the mass of $L<|z|<1$ if $L<1$. By the
first claim with $g\equiv1$ and by~\eqref{bes-tail}, the limit is
$\mu(\{|z|>L\})$, and polar coordinates give its value.
\end{proof}

\subsection{Sufficiency}
\begin{lemma}\label{lem:mixed-suff}
Conditions~\eqref{bes-ball}--\eqref{bes-tail} imply~\eqref{bes-conv}
for every $u\in B^s_{p,q}$.
\end{lemma}

\begin{proof}
For $u\in B^s_{p,q}$, the map $z\mapsto\norm{\Delta_z u}_p^q$ is
continuous and bounded by $2^q\norm{u}_p^q$, so convergence on every
fixed annulus follows from Lemma~\ref{lem:annuli-tails}. Near the
origin, the bound for the energy on $B_a$ need not be uniform in $u$;
it only has to tend to zero with $a$ for this particular $u$.
Lemma~\ref{lem:ball}, applied with the outer exponent $q$ to the
density of $\mu_\eps$, gives for $0<a\leqslant1$ and $0<\eps<\eps_0$
\begin{equation}\label{bes-local}
 \int_{B_a}\norm{\Delta_z u}_p^q\dd\mu_\eps(z)
 \bytwo{eq:localball}{bes-ball}{\leqslant} C M
 \int_{B_{4a}}\frac{\norm{\Delta_h u}_p^q}{|h|^{N+sq}}\dd h\,.
\end{equation}
By~\eqref{bes-def} the right side tends to zero as $a\downarrow0$.
Beyond radius $L>1$ the energy is bounded by
$2^q\norm{u}_p^q\mu_\eps(\{|z|>L\})$, whose limit tends to zero
as $L\uparrow\infty$ by~\eqref{eq:fixed-tails}. Splitting the
energy at $a$ and $L$, first sending $\eps\downarrow0$ and then
$a\downarrow0$ and $L\uparrow\infty$, proves~\eqref{bes-conv}.
\end{proof}

\subsection{Necessity of the ball bound}
\begin{lemma}\label{lem:mixed-moment}
If the mixed energies on the left of~\eqref{bes-conv} stay bounded as
$\eps\downarrow0$ for each fixed $u\in B^s_{p,1}$, the uniform ball
bound~\eqref{bes-ball} holds.
\end{lemma}

\begin{proof}
We use the separated sum from the necessity part of the proof of
Theorem~\ref{thm:fractional}; it belongs to the smaller space
$B^s_{p,1}$. Indeed, for the bump $v_R$ of~\eqref{eq:display-2},
the change of variables $z=Rh$ gives
\begin{equation}\label{eq:fixed-scaling}
 [v_R]_{B^s_{p,1}}
 \bytwo{eq:bump-scaling}{bes-def}{=}
 \int_{\R^N}\frac{R^s\norm{\Delta_{z/R}\varphi}_p}{|z|^{N+s}}\dd z
 =[\varphi]_{B^s_{p,1}}\,.
\end{equation}
This value is finite by~\eqref{eq:smooth-inclusion} and
Lemma~\ref{lem:bes-norms}. Also $\norm{v_R}_p=R^s\leqslant1$ for
$R\leqslant1$. Thus the $B^s_{p,1}$ norms of all the bumps used below
are bounded independently of their radii.

If~\eqref{bes-ball} fails, take $\eps_j\downarrow0$ and
$0<R_j\leqslant1$ such that the normalized $q$-moment on $B_{R_j}$
exceeds $2^{j(q+1)}$. Form the sum
$u=\sum_{j\geqslant1}2^{-j}v_{R_j}(\cdot-4je_1)$
as in~\eqref{eq:sobolev-test}. The series converges absolutely in
$B^s_{p,1}$ by~\eqref{eq:fixed-scaling} and Lemma~\ref{lem:bes-norms}.
For $|z|\leqslant1$ the translation differences of the summands have
disjoint supports, so~\eqref{eq:disjoint-translation} gives
$\norm{\Delta_zu}_p^q\geqslant2^{-jq}\norm{\Delta_zv_{R_j}}_p^q$ for
every $j$. Integrating over $B_{R_j}$ and applying the lower bound in~\eqref{eq:bump},
we obtain
\begin{equation}\label{bes-bad}
 \int_{\R^N}\norm{\Delta_z u}_p^q\dd\mu_{\eps_j}(z)
 \bytwo{eq:disjoint-translation}{eq:bump}{\geqslant}
 2^{q/p-q-jq}R_j^{-q(1-s)}
 \int_{B_{R_j}}|z|^q\dd\mu_{\eps_j}(z)>2^{q/p-q+j}\,.
\end{equation}
This contradicts the boundedness of the energies of $u$.
\end{proof}

\subsection{Identification by two bumps}
Smooth test functions identify the even measure away from the origin.
For two disjoint bumps $f$ and $g$, the translation differences of
$f+g$ and $f-g$ have the same norm at every translation that does not
move one bump onto the other. The difference of the two energies is
therefore the integral of $\mu_\eps$ against a
nonnegative profile concentrated near the separation vector of the
bumps and its reflection. As the width of the bumps tends to zero, the
normalized profiles approximate the identity, and their translates
test every compactly supported continuous function away from the
origin.
\begin{lemma}\label{lem:mixed-annuli}
If the limit in~\eqref{bes-conv} holds for every $u\in C_c^\infty(\R^N)$,
then the even measures satisfy~\eqref{bes-vague}.
\end{lemma}

\begin{proof}
We first bound the measures on compact sets away from the origin. The
normalized bump $\varphi$ of~\eqref{eq:display-2} and its translate by
$z$ have disjoint supports when $|z|\geqslant1$, and for $|z|<1$ we use
the lower bound in~\eqref{eq:bump} at $R=1$. Hence, for every $z$,
\begin{equation}\label{eq:fixed-local-mass}
 \norm{\Delta_z\varphi}_p^q
 \byeq{eq:bump}{\geqslant}2^{q/p-q}\min\{|z|^q,1\}\,.
\end{equation}
The energy of $\varphi$ has a finite limit, so integrating~\eqref{eq:fixed-local-mass}
bounds $\int\min\{|z|^q,1\}\dd\mu_\eps(z)$
uniformly for small $\eps$. In particular, $\mu_\eps(K)$ is uniformly
bounded for each compact $K\subset\R^N\setminus\{0\}$, on which the
weight $\min\{|z|^q,1\}$ has a positive minimum. By~\eqref{eq:smooth-inclusion},
every $v\in W^{1,p}(\R^N)$ satisfies
\begin{equation}\label{eq:fixed-W1p-bound}
 \norm{\Delta_z v}_p^q
 \leqslant \max\{\norm{\nabla v}_p^q,2^q\norm{v}_p^q\}
           \min\{|z|^q,1\}\,,
\end{equation}
so, by the uniform weighted moment bound, every smooth compactly
supported test function has finite energy for the same range of
$\eps$.

Fix a displacement $y\ne0$ and a width $0<t<|y|/2$, and let
$f(x)=\varphi(x/t)$ and $g(x)=f(x-y)$. The functions $f+g$ and $f-g$
have the same absolute value. If a translation does not carry one bump
onto the other, changing the sign of $g$ also leaves the norm of the
translation difference unchanged. The two norms can therefore differ
only for $z$ within $t/2$ of $y$ or $-y$.

Write $T_w f(x)=f(x+w)$ and $m=\norm{f}_p^p$. Since
$T_z g=T_{z-y}f$, the translation difference of $f\mp g$ is the sum of
the four terms $T_z f-f\mp(T_{z-y}f-g)$. For $|z-y|<t/2$ the only
possible overlap among their supports is between $f$ and $T_{z-y}f$.
The isolated terms $T_z f$ and $g$ each contribute $m$ to the $p$th
power of the norm. We keep both contributions, because this power will
later be raised to $q/p$. Thus
\begin{equation}\label{eq:fixed-pair}
 \begin{aligned}
 \norm{\Delta_z(f-g)}_p^p&=2m+\norm{f+T_{z-y}f}_p^p,\\
 \norm{\Delta_z(f+g)}_p^p&=2m+\norm{f-T_{z-y}f}_p^p\,.
 \end{aligned}
\end{equation}
At $z=y$ we have $T_y g=f$. Figure~\ref{fig:two-bump} shows how the
middle copies cancel in $\Delta_y(f+g)$ and reinforce one another in
$\Delta_y(f-g)$.

\begin{figure}
\centering
\includegraphics{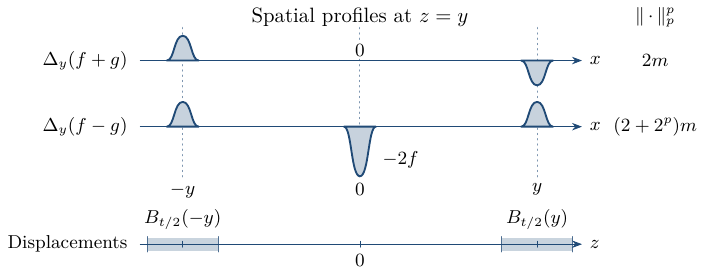}
\caption{Schematic profiles for the two-bump test in
Lemma~\ref{lem:mixed-annuli} along the line through $y$. At $z=y$ the middle copies cancel in
$\Delta_y(f+g)$ and give $-2f$ in $\Delta_y(f-g)$. Each outer copy
contributes $m=\|f\|_p^p$ in~\eqref{eq:fixed-pair}. The lower axis shows
the shifts $z$. Outside the two shaded neighborhoods the norms agree,
as expressed by~\eqref{eq:fixed-cross}.}
\label{fig:two-bump}
\end{figure}

After raising to the power $q/p$, the difference of the two norms near
$y$ is therefore $K_t(z-y)$, where
\begin{equation}\label{bes-probe}
 K_t(w)=\big(2m+\norm{f+T_w f}_p^p\big)^{q/p}
       -\big(2m+\norm{f-T_w f}_p^p\big)^{q/p}\,.
\end{equation}
The same calculation with the two bumps interchanged applies near $-y$,
and the two neighborhoods are disjoint because $|y|>2t$. Outside them
the supports of $\Delta_z f$ and $\Delta_z g$ are disjoint, so changing
the sign of $\Delta_z g$ leaves the norm unchanged. For every $z$ we
obtain
\begin{equation}\label{eq:fixed-cross}
 \norm{\Delta_z(f-g)}_p^q-\norm{\Delta_z(f+g)}_p^q
 \bytwo{eq:fixed-pair}{bes-probe}{=}K_t(z-y)+K_t(z+y)\,.
\end{equation}
The function $K_t$ is even, and continuous by the continuity of
translations in $L^p$. It is nonnegative because $f\geqslant0$, and it
vanishes for $|w|\geqslant t/2$ because the supports of $f$ and $T_wf$
are then disjoint. Its value at zero is
$m^{q/p}((2+2^p)^{q/p}-2^{q/p})>0$, also when $p=1$ or $q=1$. Thus its
integral is positive and finite.

Normalize $K_t$ by its integral and write $h_t=K_t/\int K_t$. For each
fixed $y$ with $|y|>2t$, the smooth tests $f-g$ and $f+g$ have finite
limiting energies; we integrate~\eqref{eq:fixed-cross} and subtract
these limits. Since both $K_t$ and the measures are even, the two terms
on the right of~\eqref{eq:fixed-cross} have equal integrals, for
$\mu_\eps$ as well as for $\mu$. Thus
\begin{equation}\label{eq:fixed-probe-limit}
 \int h_t(y-z)\dd\mu_\eps(z)
 \bytwo{eq:fixed-cross}{bes-conv}{\longrightarrow}
 \int h_t(y-z)\dd\mu(z)
 \qquad(\eps\downarrow0,\ |y|>2t)\,.
\end{equation}

It remains to pass from the translates of $h_t$ to an arbitrary
$\psi\in C_c(\R^N\setminus\{0\})$. Extend $\psi$ by zero at the origin.
For all small $t>0$, the support of $\psi$ lies in $\{|y|>2t\}$,
and its closed $t/2$-neighborhood lies in a single compact set
$K$ away from zero. Multiply~\eqref{eq:fixed-probe-limit} by $\psi(y)$
and integrate in $y$. For fixed $t$, the left integrand is bounded on
the support of $\psi$ by
$\|\psi\|_\infty\|h_t\|_\infty\mu_\eps(K)$, uniformly for small $\eps$.
Dominated convergence and Fubini's theorem give
\begin{equation}\label{eq:fixed-smoothed-test}
 \lim_{\eps\downarrow0}\int(\psi*h_t)(z)\dd\mu_\eps(z)
 \byeq{eq:fixed-probe-limit}{=}\int(\psi*h_t)(z)\dd\mu(z),
 \qquad (\psi*h_t)(z)=\int\psi(z-w)h_t(w)\dd w\,.
\end{equation}
Here we used the evenness of $h_t$. Since $h_t$ has mass one and is
supported in $\overline B_{t/2}$, uniform continuity gives
$\|\psi*h_t-\psi\|_\infty\to0$ as $t\downarrow0$.
The error made by replacing $\psi*h_t$ with $\psi$ on either side of~\eqref{eq:fixed-smoothed-test}
is bounded by this norm times the
corresponding mass of $K$. Those masses are uniformly bounded by~\eqref{eq:fixed-local-mass}
and local finiteness of $\mu$.
This proves~\eqref{bes-vague}.
\end{proof}

\subsection{The exterior mass}
The vague convergence~\eqref{bes-vague} does not see mass that escapes
to infinity. A single bump detects it: every translation longer than
the diameter of its support contributes the same amount, so its total
energy determines the exterior mass once the contribution of bounded
translations is known.
\begin{lemma}\label{lem:mixed-exterior}
Assume~\eqref{bes-vague}. If~\eqref{bes-conv} holds at the normalized
bump $\varphi$ of Section~\ref{sec:prelim}, then~\eqref{bes-tail} holds.
\end{lemma}

\begin{proof}
For $L>1$, the mass outside $B_1$ is at least the mass of
$1<|z|<L$. Lemma~\ref{lem:annuli-tails}, followed by $L\uparrow\infty$,
therefore gives
\begin{equation}\label{eq:fixed-exterior-lower}
 \liminf_{\eps\downarrow0}\mu_\eps(\{|z|>1\})
 \bylemma{lem:annuli-tails}{\geqslant}\mu(\{|z|>1\})\,.
\end{equation}
For the upper bound, observe that $\norm{\Delta_z\varphi}_p^q=2^{q/p}$
when $|z|>1$. Given $0<a<1$, subtract the energy on $a<|z|<1$ from
the total energy of $\varphi$. The remainder includes the entire
exterior contribution and a nonnegative contribution from $B_a$. Thus
\begin{multline}\label{eq:fixed-exterior-upper}
 2^{q/p}\limsup_{\eps\downarrow0}\mu_\eps(\{|z|>1\})
 \overset{\text{\normalfont(\ref{bes-conv}), Lem.~\ref{lem:annuli-tails}}}{\leqslant}
 [\varphi]_{B^s_{p,q}}^q
 -\int_{a<|z|<1}\norm{\Delta_z\varphi}_p^q\dd\mu(z)\\
 \byeq{bes-def}{=} 2^{q/p}\mu(\{|z|>1\})
 +\int_{B_a}\norm{\Delta_z\varphi}_p^q\dd\mu(z)\,.
\end{multline}
The last integral tends to zero with $a$ because
$[\varphi]_{B^s_{p,q}}<\infty$. The two bounds give~\eqref{bes-tail}.
\end{proof}

\subsection{Proof of Theorem~\ref*{bes-main}}\label{proof:bes-main}
Lemma~\ref{lem:annuli-tails} and the small-ball estimate~\eqref{bes-local}
control the three ranges of translations in the sufficiency argument.
For the converse, a separated sum of bumps tests the small balls, a pair
of smooth bumps identifies the measure away from the origin, and one
normalized bump determines the remaining exterior mass.

\begin{proof}
Lemma~\ref{lem:mixed-suff} proves sufficiency. Conversely, assume~\eqref{bes-conv}
on $B^s_{p,q}$. By~\eqref{eq:smooth-inclusion},
$C_c^\infty\subset B^s_{p,1}\subset B^s_{p,q}$. Testing on $B^s_{p,1}$
gives the ball bound~\textup{(1)} by Lemma~\ref{lem:mixed-moment}.
Testing on $C_c^\infty$ gives the annular limit~\textup{(2)} by
Lemma~\ref{lem:mixed-annuli}. Convergence at $\varphi$ then gives the
exterior mass~\textup{(3)} by Lemma~\ref{lem:mixed-exterior}.
\end{proof}

\subsection{An oscillating kernel}
Convergence of the measures does not require pointwise convergence of
their densities, even for even kernels. Let $z_1$ be the first
coordinate of $z$ and take
\begin{equation}\label{eq:fixed-osc}
 \rho_\eps(z)=|z|^{-N-sq}\big(1+\tfrac12\cos(z_1/\eps)\big)
 \qquad(z\ne0)\,.
\end{equation}
The density is bounded above by $\tfrac32|z|^{-N-sq}$, so polar
coordinates give~\eqref{bes-ball} with
$M=3|\mathbb S^{N-1}|/(2q(1-s))$. For each test in~\eqref{bes-vague},
its product with the fractional density is integrable, and the
Riemann--Lebesgue lemma makes the oscillatory contribution vanish. The
same argument applies on $|z|>1$, where the density is integrable
without a cutoff at infinity, and gives~\eqref{bes-tail}. Thus all
three conditions hold, although $\rho_\eps(z)$ fails to converge at
every point with $z_1\ne0$.

\section{The supremum endpoint and Besov test spaces}\label{sec:fixed-end}
The sampled supremum~\eqref{sup-def} depends on $\mu_\eps$ only through
its support in $\R^N\setminus\{0\}$. To test that support we construct
a function whose largest normalized differences occur inside a
prescribed pair of opposite balls. We then return to the integral
energy~\eqref{eq:F} and ask what changes when its test space is
$B^s_{p,q}$.

\subsection{A test function with a strict maximum}
For necessity we need a single smooth function that separates a chosen
displacement from every displacement outside two small neighborhoods.
We start from a plane wave $\cos(\xi\cdot x)$, whose translation
quotient is an explicit multiple of $|\sin(\xi\cdot z/2)|/|z|^s$, choose
$\xi$ so that this profile has its maximum exactly at $\pm y$, and then
truncate the wave by a wide cutoff, which changes the quotient by a
uniformly small amount.
\begin{lemma}\label{lem:gap-test}
Let $D$ be an open ball centered at $y$ with $0\notin\overline D$.
There exists a real $u\in C_c^\infty(\R^N)$ for which
\begin{equation}\label{eq:gap-test}
 \sup_{z\notin D\cup(-D),\ z\ne0}\frac{\norm{\Delta_z u}_p}{|z|^s}
 <\frac{\norm{\Delta_y u}_p}{|y|^s}\,.
\end{equation}
\end{lemma}

\begin{proof}
\step{Step 1: the limiting profile}
The function $t\mapsto|\sin t|/t^s$ on $t>0$ has a unique maximum at
the point $t_s\in(0,\pi/2)$ satisfying $t_s\cot t_s=s$. Indeed, on
$(0,\pi/2)$ the derivative of $\sin t/t^s$ has the sign of
$t\cot t-s$, and $t\cot t$ decreases from one to zero there, since
$\sin t\cos t<t$ for $t>0$. At and beyond $\pi/2$ the quotient is at
most $(\pi/2)^{-s}$, strictly below its value at $t_s$.

Choose $\xi=2t_s y/|y|^2$, so that $\xi\cdot y/2=t_s$. The continuous
function $z\mapsto |\sin(\xi\cdot z/2)|/|z|^s$ on $z\ne0$ attains its
maximum exactly at $y$ and $-y$: among all $z$ with a given projection
onto the line through $y$, the numerator is fixed and the denominator
is smallest on that line, and on the line the one-dimensional
maximization applies. The function extends continuously by zero at the
origin and tends to zero at infinity, so its supremum outside
$D\cup(-D)$ is strictly smaller than its maximum. The one-dimensional
profile in Figure~\ref{fig:missing-ball} illustrates this strict
inequality.

\begin{figure}
\centering
\includegraphics{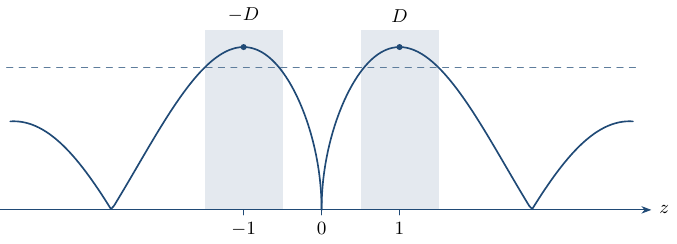}
\caption{The limiting profile $|\sin(t_{1/2}z)|/\sqrt{|z|}$ in dimension one,
with $s=1/2$, $y=1$ and $D=(1/2,3/2)$. The dots mark its two maxima.
The dashed line is its supremum outside the shaded intervals, attained
at $z=\pm3/2$. Uniform approximation transfers this strict inequality
to a single smooth test function in Lemma~\ref{lem:gap-test}.}
\label{fig:missing-ball}
\end{figure}

\step{Step 2: the truncated wave}
To obtain a real compactly supported test, choose
$\eta\in C_c^\infty(\R^N;\R)$ with $\norm{\eta}_p=1$ and put
$u_L(x)=L^{-N/p}\eta(x/L)\cos(\xi\cdot x)$ for $L\geqslant1$. We
approximate the entire translation quotient of $u_L$ by a positive
multiple of $|\sin(\xi\cdot z/2)|/|z|^s$, uniformly in $z$, so that a
single value of $L$ works for all displacements.

In $u_L(x+z)$ replace $\eta((x+z)/L)$ by $\eta(x/L)$. By~\eqref{eq:smooth-inclusion},
the resulting error has $L^p$ norm at most
$\min\{2,|z|\norm{\nabla\eta}_p/L\}$. The identity for the difference
of two cosines and the change of variables $x=Lw$ give the norm of the
remaining difference as $2|\sin(\xi\cdot z/2)| A_L(\xi\cdot z/2)$,
where
\begin{equation}\label{eq:fixed-phase}
 A_L(\theta)=\left(\int_{\R^N}|\eta(w)|^p
       |\sin(L\xi\cdot w+\theta)|^p\dd w\right)^{1/p},\qquad
 c_p=\left(\frac1{2\pi}\int_0^{2\pi}|\sin t|^p\dd t\right)^{1/p}\,.
\end{equation}
As $L\to\infty$, $A_L(\theta)\to c_p$ uniformly in $\theta$. Indeed,
approximate the continuous periodic function $|\sin t|^p$ uniformly by
trigonometric polynomials. Since $\norm{\eta}_p=1$, the constant term of
each polynomial contributes its period average. For each nonzero mode
$k$, the integral of $|\eta(w)|^p e^{ikL\xi\cdot w}$ tends to zero by
the Riemann--Lebesgue lemma, and the factor $e^{ik\theta}$ has modulus
one, so the convergence is uniform in $\theta$ for each polynomial.
Uniform approximation, followed by taking $p$th roots, gives the
assertion.

To control the error from the cutoff at every displacement, use
$\min\{a,b\}\leqslant a^{1-s}b^s$ for $a,b\geqslant0$. For $z\ne0$,
\begin{equation}\label{eq:fixed-wave-ends}
 \frac{\min\{2,|z|\norm{\nabla\eta}_p/L\}}{|z|^s}
 \leqslant 2^{1-s}\left(\frac{\norm{\nabla\eta}_p}{L}\right)^s\,.
\end{equation}
The same elementary inequality gives
$|\sin(\xi\cdot z/2)|/|z|^s\leqslant(|\xi|/2)^s$. The reverse triangle
inequality, \eqref{eq:fixed-phase} and~\eqref{eq:fixed-wave-ends} now yield
\begin{multline}\label{eq:fixed-wave}
 \sup_{z\ne0}\frac{\big|\norm{\Delta_z u_L}_p
       -2c_p|\sin(\xi\cdot z/2)|\big|}{|z|^s}\\
 \bytwo{eq:fixed-phase}{eq:fixed-wave-ends}{\leqslant}
 2^{1-s}\left(\frac{\norm{\nabla\eta}_p}{L}\right)^s
   +2(|\xi|/2)^s\sup_{\theta\in\R}|A_L(\theta)-c_p|
 \longrightarrow0\,.
\end{multline}
Since $c_p>0$, the value of the limiting profile
$2c_p|\sin(\xi\cdot z/2)|/|z|^s$ at $y$ exceeds its supremum outside
$D\cup(-D)$ by some $\delta>0$. Fix $L$ so large that the left side of~\eqref{eq:fixed-wave}
is less than $\delta/3$. Then $u=u_L$ satisfies~\eqref{eq:gap-test}.
\end{proof}

\subsection{Proof of Theorem~\ref*{sup-main}}\label{proof:sup-main}
Continuity of the translation quotient supplies the lower bound once
the kernel charges a ball on which that quotient is close to its
supremum. For the converse, Lemma~\ref{lem:gap-test} gives a single
smooth function whose quotient at the center of a missing ball strictly
exceeds all values available to the even kernel.

\begin{proof}
Assume first that each ball with closure away from zero eventually has
positive $\mu_\eps$-mass. For fixed $u\in B^s_{p,\infty}$ its translation
quotient is continuous on the punctured space and bounded above by
$[u]_{B^s_{p,\infty}}$. If the latter is zero, every $S_\eps(u)$ is zero.
Otherwise take any $0<b<[u]_{B^s_{p,\infty}}$. The quotient exceeds $b$
on an open ball with closure away from zero. For all sufficiently small
$\eps$ this ball has positive mass, so $S_\eps(u)\geqslant b$.
Letting $b$ increase to the seminorm proves sufficiency.

Conversely, if the support condition fails, choose an open ball $D$
with closure away from zero and a sequence $\eps_j\downarrow0$ for which
$\mu_{\eps_j}(D)=0$. Evenness gives $\mu_{\eps_j}(-D)=0$ for every $j$.
Take $u$ from Lemma~\ref{lem:gap-test}. It belongs to $B^s_{p,\infty}$
by~\eqref{eq:firstorder} and~\eqref{eq:besov-norm}. For all $j$,
\begin{equation}\label{eq:fixed-wave-gap}
 S_{\eps_j}(u)\byeq{sup-def}{\leqslant}
 \sup_{z\notin D\cup(-D),\,z\ne0}\frac{\norm{\Delta_z u}_p}{|z|^s}
 \byeq{eq:gap-test}{<}\frac{\norm{\Delta_yu}_p}{|y|^s}
 \byeq{bes-def}{\leqslant}[u]_{B^s_{p,\infty}}\,.
\end{equation}
The middle term is a strict upper bound for $S_{\eps_j}(u)$ independent
of $j$, which contradicts the convergence $S_{\eps_j}(u)\to[u]_{B^s_{p,\infty}}$.
\end{proof}

\subsection{Proof of Corollary~\ref*{bes-tests}}\label{proof:bes-tests}
For finite limits we use Theorem~\ref{bes-main} with $q=p$.
Lemma~\ref{lem:annuli-tails} gives the lower bound at functions with
infinite Gagliardo seminorm, and Lemma~\ref{lem:besov-tests} gives an
explicit such function when $q>p$. For necessity, the test functions
of Lemmas~\ref{lem:mixed-moment}--\ref{lem:mixed-exterior} already
belong to $B^s_{p,1}$.

\begin{proof}
\step{Sufficiency and the finite values}
Suppose first that~\eqref{bes-ball}--\eqref{bes-tail} hold with the
exponent $p$. At every $u\in W^{s,p}$, Theorem~\ref{bes-main} with $q=p$
gives the claimed finite limit. If $q\leqslant p$, then
$B^s_{p,q}\subset B^s_{p,p}=W^{s,p}$ by~\eqref{eq:besov-norm}.
If $q>p$, the inclusion $\ell^p\subset\ell^q$ in~\eqref{eq:besov-norm}
and Lemma~\ref{lem:bes-norms} give $W^{s,p}\subset B^s_{p,q}$.

\step{The infinite values}
Take any $u\in L^p$ with $[u]_{s,p}=\infty$, and restrict the
nonnegative integrand of $\F_\eps(u)$ to $1/L<|z|<L$, where $L>1$.
Lemma~\ref{lem:annuli-tails}, applied to the bounded continuous weight
$\norm{\Delta_z u}_p^p$, gives
\begin{equation}\label{bes-infty}
 \liminf_{\eps\downarrow0}\F_\eps(u)\bylemma{lem:annuli-tails}{\geqslant}
 \int_{1/L<|z|<L}\frac{\norm{\Delta_z u}_p^p}{|z|^{N+sp}}\dd z
 \byeq{eq:seminorm}{\longrightarrow}\infty\qquad(L\uparrow\infty)\,.
\end{equation}
Together with the finite case, this gives the extended-valued limit
for every $u\in L^p(\R^N)$, and the limit is finite exactly on
$W^{s,p}$.

To see explicitly that infinite limits occur when $q>p$, take
$c_j=(j+1)^{-1/p}$, $j\geqslant0$. Then $c\in\ell^q$ (also for
$q=\infty$) but $\sum_j|c_j|^p=\infty$, and Lemma~\ref{lem:besov-tests}
gives $U_c\in B^s_{p,q}$. Apply its lower bound~\eqref{eq:besov-lower}
with the fixed density $|z|^{-N-sp}$ in place of $\rho_\eps$. Polar
integration in~\eqref{eq:besov-balls} gives
$d_{\eps,j}=|\mathbb S^{N-1}|/[p(1-s)]$ at every scale. Thus the
contribution of $B_1$ to $[U_c]_{s,p}^p$ is infinite, and
$U_c\notin W^{s,p}$.

\step{Necessity}
The asserted convergence on $B^s_{p,q}$ in particular holds on
$B^s_{p,1}\subset B^s_{p,q}\cap W^{s,p}$, where all target values are
finite. Apply Lemma~\ref{lem:mixed-moment} with outer exponent $p$ to
obtain~\eqref{bes-ball}. Since $C_c^\infty\subset B^s_{p,1}$, the smooth
tests in Lemmas~\ref{lem:mixed-annuli} and~\ref{lem:mixed-exterior} give~\eqref{bes-vague}
and~\eqref{bes-tail}, both with exponent $p$.
\end{proof}

\section{The fixed-order \texorpdfstring{$\Gamma$}{Gamma}-limit}
\label{sec:fixed-gamma}

For $1\leqslant p,q<\infty$ and a fixed $0<s<1$, write
\begin{equation}\label{eq:gamma-energies}
 E_\eps(u)=\int_{\R^N}\norm{\Delta_z u}_p^q\dd\mu_\eps(z),
 \qquad
 E(u)=[u]_{B^s_{p,q}}^q
 \qquad(u\in L^p(\R^N))\,,
\end{equation}
with $E(u)=+\infty$ when $u\notin B^s_{p,q}(\R^N)$. Pointwise
convergence on $B^s_{p,q}$ needs the ball bound~\eqref{bes-ball}
because a single rough function can collect the radii at which the
normalized $q$-moment is large (Lemma~\ref{lem:mixed-moment}).
$\Gamma$-convergence asks less. The liminf inequality only uses the
convergence of $\mu_\eps$ on annuli, and recovery sequences may be
mollified. A smooth function has $\norm{\Delta_zu}_p\leqslant
|z|\norm{\nabla u}_p$, so it sees short translations only through
$\int_{B_a}|z|^q\dd\mu_\eps$, and it suffices that this quantity does
not concentrate:
\begin{equation}\label{eq:fixed-no-concentration}
 \lim_{a\downarrow0}\limsup_{\eps\downarrow0}
       \int_{B_a}|z|^q\dd\mu_\eps(z)=0\,.
\end{equation}
The ball bound~\eqref{bes-ball} implies~\eqref{eq:fixed-no-concentration},
since it gives $\int_{B_a}|z|^q\dd\mu_\eps\leqslant Ma^{q(1-s)}$ for
$a\leqslant1$ and small $\eps$.

\begin{theorem}\label{thm:fixed-gamma}
Let $1\leqslant p,q<\infty$ and $0<s<1$. The following assertions are
equivalent.
\begin{enumerate}
\item[\textup{(i)}] The measures satisfy~\eqref{bes-vague},
      \eqref{bes-tail}, and~\eqref{eq:fixed-no-concentration}.
\item[\textup{(ii)}] $E_\eps(u)\to E(u)$ for every
      $u\in C_c^\infty(\R^N)$.
\item[\textup{(iii)}] $E_\eps$ $\Gamma$-converges to $E$ in the strong
      $L^p(\R^N)$ topology.
\end{enumerate}
Under these conditions, $E_\eps(u)\to E(u)$ also holds for every
$u\in W^{1,p}(\R^N)$.
\end{theorem}

\begin{proof}
\step{Step 1: the kernel conditions and the smooth tests}
Assume~\eqref{bes-vague} and~\eqref{bes-tail}, and put
$\dd\mu(z)=|z|^{-N-sq}\dd z$. For every $a>0$ and every bounded continuous
function $g$ on the punctured space, Lemma~\ref{lem:annuli-tails} gives
convergence of the integrals of $g$ on $a<|z|<L$ for fixed $L>a$. The
absolute contribution from $|z|>L$ is bounded by $\norm{g}_\infty$ times
the exterior mass, whose limit is $\mu(\{|z|>L\})$ by~\eqref{eq:fixed-tails}.
Letting $L\uparrow\infty$ therefore gives
\begin{equation}\label{eq:fixed-exterior-tests}
 \int_{|z|>a}g(z)\dd\mu_\eps(z)
 \longrightarrow \int_{|z|>a}g(z)\dd\mu(z)
 \qquad(a>0)\,.
\end{equation}

If \textup{(ii)} holds, Lemmas~\ref{lem:mixed-annuli}
and~\ref{lem:mixed-exterior} give the two measure conditions above. Apply~\eqref{eq:fixed-exterior-tests}
with $g(z)=\norm{\Delta_z\varphi}_p^q$ for
the normalized bump used in~\eqref{eq:fixed-local-mass}. Subtracting the
exterior energy from the total energy of $\varphi$, which converges by
\textup{(ii)}, shows that the energy on $B_a$ converges to its integral
against $\mu$. By~\eqref{eq:fixed-local-mass}, for $0<a<1$,
\begin{equation}\label{eq:gamma-small-ball}
 \limsup_{\eps\downarrow0}\int_{B_a}|z|^q\dd\mu_\eps(z)
 \leqslant 2^{q-q/p}\int_{B_a}
       \norm{\Delta_z\varphi}_p^q|z|^{-N-sq}\dd z\,.
\end{equation}
The right side tends to zero as $a\downarrow0$, since
$\varphi\in B^s_{p,q}$. This proves \textup{(i)}.

Conversely, assume \textup{(i)} and fix $u\in W^{1,p}$. The integrand
$g(z)=\norm{\Delta_z u}_p^q$ is bounded and continuous, so~\eqref{eq:fixed-exterior-tests}
applies. On $B_a$,
\eqref{eq:firstorder} bounds its integral against $\mu_\eps$ by
$\norm{\nabla u}_p^q\int_{B_a}|z|^q\dd\mu_\eps$. The limit superior of
this bound tends to zero by~\eqref{eq:fixed-no-concentration}. The
integral against $\mu$ on $B_a$ tends to zero as well, because
$u\in W^{1,p}\subset B^s_{p,q}$. This proves convergence on $W^{1,p}$
and, in particular, \textup{(ii)}.

\step{Step 2: the $\Gamma$-liminf and recovery sequences}
Assume \textup{(i)}. Fix a sequence $\eps_n\to0$ and let $u_n\to u$
strongly in $L^p$. By~\eqref{eq:translation-comparison},
$\norm{\Delta_z u_n}_p$ converges uniformly in $z$ to
$\norm{\Delta_z u}_p$. All these norms are bounded by a fixed constant
because $(u_n)_n$ is bounded in $L^p$, so their $q$th powers converge
uniformly as well. If $A=\{a<|z|<L\}$ with $0<a<L<\infty$, then
Lemma~\ref{lem:annuli-tails} gives a uniform bound on $\mu_{\eps_n}(A)$.
The error from replacing $u_n$ by $u$ in the integral over $A$ tends
to zero, and the integral with $u$ converges by the same lemma. Since
the total energy dominates the energy on $A$,
\begin{equation}\label{eq:gamma-liminf}
 \liminf_{n\to\infty}E_{\eps_n}(u_n)
 \geqslant \int_A\norm{\Delta_z u}_p^q\dd\mu(z)\,.
\end{equation}
Letting $a\downarrow0$ and $L\uparrow\infty$ and using monotone
convergence gives the $\Gamma$-liminf inequality.

For recovery, first let $E(u)<\infty$. Let $\eta_\delta$ be a
nonnegative smooth compactly supported mollifier of mass one and put
$u_\delta=u*\eta_\delta$. Then $u_\delta\to u$ in $L^p$, and
$u_\delta\in W^{1,p}$ by Young's inequality applied to $\eta_\delta$
and its derivatives. Since translations commute with convolution,
$\norm{\Delta_z u_\delta}_p\leqslant\norm{\Delta_z u}_p$ for every
$z$. The difference norms converge for each $z$ by~\eqref{eq:translation-comparison},
so dominated convergence gives
$E(u_\delta)\to E(u)$. For each fixed $\delta$, Step~1 gives
$E_{\eps_n}(u_\delta)\to E(u_\delta)$. Choose $\delta_k\downarrow0$ and
strictly increasing integers $n_k$ such that
$E_{\eps_n}(u_{\delta_k})\leqslant E(u_{\delta_k})+1/k$ for $n\geqslant n_k$.
Set $u_n=u_{\delta_k}$ for $n_k\leqslant n<n_{k+1}$ and $u_n=u$ for
$n<n_1$. Then $u_n\to u$ strongly and
$\limsup_nE_{\eps_n}(u_n)\leqslant E(u)$. When $E(u)=+\infty$, the
constant sequence satisfies the recovery inequality. This proves
\textup{(iii)}.

\step{Step 3: recovery sequences and convergence on smooth tests}
Assume \textup{(iii)}. Fix an arbitrary sequence $\eps_n\to0$ and set
$G_n=E_{\eps_n}^{1/q}$ and $G=E^{1/q}$. By Minkowski's inequality,
$G_n$ satisfies the triangle inequality. If $\eta$ is a nonnegative
mollifier of mass one, then $G_n(b*\eta)\leqslant G_n(b)$ for each
$b\in L^p$, by the same contraction of translation differences as above.

Choose a nonzero nonnegative $v\in C_c^\infty(\R^N)$, a recovery
sequence $v_n\to v$ in $L^p$, and a fixed nonnegative
$\eta\in C_c^\infty(\R^N)$ of mass one. The function $w=v*\eta$ is
compactly supported and nonzero. Fix $R\geqslant1$ greater than the
diameter of its support. For each $z\ne0$, take
$k=\lceil R/|z|\rceil$. Then $\norm{\Delta_{kz}w}_p=2^{1/p}\norm{w}_p$,
and $k\leqslant(R+1)/\min\{|z|,1\}$. By~\eqref{eq:general-telescope},
there is $c>0$ such that
$\norm{\Delta_z w}_p\geqslant c\min\{|z|,1\}$ for every $z$.
Applying Young's inequality to the difference of the mollifier gives
\begin{equation}\label{eq:gamma-mollified-difference}
 \norm{\Delta_z((v_n-v)*\eta)}_p
 \leqslant\min\{2,|z|\norm{\nabla\eta}_1\}\norm{v_n-v}_p\,.
\end{equation}
Since $\min\{2,|z|\norm{\nabla\eta}_1\}
\leqslant\max\{2,\norm{\nabla\eta}_1\}\min\{|z|,1\}$, for all large
$n$ we have $\norm{\Delta_z(v_n*\eta)}_p
\geqslant(c/2)\min\{|z|,1\}$ for every $z$. The recovery inequality at
$v$ bounds $G_n(v_n)$ for all large $n$. After integrating the lower bound,
we obtain
\begin{equation}\label{eq:gamma-moment-lower}
 \left(\frac c2\right)^q\int_{\R^N}\min\{|z|^q,1\}\dd\mu_{\eps_n}(z)
 \leqslant G_n(v_n*\eta)^q\leqslant G_n(v_n)^q\,.
\end{equation}
Thus the weighted moment is uniformly bounded for all large $n$.
Together with~\eqref{eq:smooth-inclusion}, this implies
$G_n(b)\leqslant C\norm{b}_{W^{1,p}}$ for every $b\in W^{1,p}$, with
$C$ independent of $b$ and $n$ for all large $n$.

Now fix $u\in C_c^\infty(\R^N)$, let $u_n$ be a recovery sequence for
$u$, and let $\eta_\delta$ be the mollifier of Step~2. Decompose
$u=(u-u*\eta_\delta)+(u-u_n)*\eta_\delta+u_n*\eta_\delta$. The
triangle inequality, contraction, and the uniform bound give
\begin{equation}\label{eq:gamma-triangle}
 G_n(u)\leqslant G_n(u_n)
     +C\norm{u-u*\eta_\delta}_{W^{1,p}}
     +C\norm{(u-u_n)*\eta_\delta}_{W^{1,p}}\,.
\end{equation}
For fixed $\delta$ the last term is bounded by
$C(1+\norm{\nabla\eta_\delta}_1)\norm{u-u_n}_p$ and tends to zero.
Taking the limit superior and then letting $\delta\downarrow0$ gives
$\limsup_n G_n(u)\leqslant G(u)$, since $u*\eta_\delta\to u$ in
$W^{1,p}$. The $\Gamma$-liminf inequality on the constant sequence
gives $\liminf_n G_n(u)\geqslant G(u)$. This proves \textup{(ii)}
because $\eps_n\to0$ was arbitrary.
\end{proof}

\begin{example}\label{ex:fixed-gamma}
For $0<\eps<1/2$ and $z\ne0$, set
\begin{equation}\label{eq:gamma-example}
 \rho_\eps(z)=|z|^{-N-sq}
   \left(1+\log(1/\eps)\,\mathbf 1_{\{\eps/2<|z|<\eps\}}\right)\,.
\end{equation}
The added term is supported in $B_\eps$, so~\eqref{bes-vague} and~\eqref{bes-tail}
hold. By polar coordinates, its contribution to the
$q$-moment is $C_{N,s,q}\eps^{q(1-s)}\log(1/\eps)$, with
$C_{N,s,q}=|\mathbb S^{N-1}|(1-2^{-q(1-s)})/(q(1-s))>0$, and this
tends to zero as $\eps\downarrow0$. The contribution of the fixed
fractional density on $B_a$ is $|\mathbb S^{N-1}|a^{q(1-s)}/(q(1-s))$,
so~\eqref{eq:fixed-no-concentration} holds, and
Theorem~\ref{thm:fixed-gamma} gives the $\Gamma$-limit and convergence
on smooth tests. At $R=\eps$, however, the added term contributes
$C_{N,s,q}\log(1/\eps)$ to the quotient in~\eqref{bes-ball}, so the
ball bound fails. The proof of Lemma~\ref{lem:mixed-moment} then gives
a sequence $\eps_n\downarrow0$ and a fixed function in $B^s_{p,1}$
whose energies tend to infinity along that sequence. Thus~\eqref{bes-conv}
fails on $B^s_{p,q}\supset B^s_{p,1}$, and the
condition~\eqref{eq:fixed-no-concentration} is strictly weaker
than~\eqref{bes-ball}.
\end{example}

\section*{Acknowledgments}
\noindent G.~Di~F. and A.~P. are members of the Gruppo Nazionale per l'Analisi
Matematica, la Probabilit\`a e le loro Applicazioni (GNAMPA), which is part
of the Istituto Nazionale di Alta Matematica (INdAM).

\section*{Funding}
\noindent The research of E.~D. was supported by the Austrian Science Fund (FWF)
through projects 10.55776/F65, 10.55776/Y1292, 10.55776/P35359, and
10.55776/F100800. The work of G.~Di~F. was partially supported by the GNAMPA
Project CUP\_E53C25002010001, and by the University of Naples Federico~II
through the FRA Project-B ``VarMoCry'' on Variational Analysis and Modeling
of Liquid Crystals. The research of A.~P. was partially supported by the
GNAMPA project \emph{Structures of sub-Riemannian hypersurfaces in Heisenberg
groups}.

\section*{Declarations} 
\noindent \textit{AI usage.} Partially AI-assisted: the core mathematical approach was
human-led, with Claude and ChatGPT used to assist in drafting some ideas.
The authors take full responsibility for the paper's contents.\\
\textit{Data availability.} The manuscript contains no associated data. \\
\textit{Conflict of interest.} The authors declare that they have no
conflicts of interest. \\
\textit{Author contributions.} All authors contributed equally to this work.


\begin{thebibliography}{11}
\bibitem{BBM}
J.~Bourgain, H.~Brezis and P.~Mironescu,
\emph{Another look at Sobolev spaces}, in Optimal Control and Partial
Differential Equations, IOS Press, Amsterdam, 2001, pp.~439--455.

\bibitem{CDKNP}
V.~Crismale, L.~De Luca, A.~Kubin, A.~Ninno and M.~Ponsiglione,
\emph{The variational approach to $s$-fractional heat flows and the limit
cases $s\to0^+$ and $s\to1^-$}, J. Funct. Anal. \textbf{284} (2023),
Paper No.~109851.

\bibitem{DDGexchange}
E.~Davoli, G.~Di Fratta and R.~Giorgio,
\emph{A Bourgain--Brezis--Mironescu formula accounting for nonlocal
antisymmetric exchange interactions},
SIAM J. Math. Anal. \textbf{56} (2024), 6995--7013.
\href{https://doi.org/10.1137/24M1632577}{doi:10.1137/24M1632577}.

\bibitem{DDP}
E.~Davoli, G.~Di Fratta and V.~Pagliari,
\emph{Sharp conditions for the validity of the
Bourgain--Brezis--Mironescu formula},
Proc. Roy. Soc. Edinburgh Sect. A \textbf{156} (2026), 69--92.

\bibitem{DDGP}
E.~Davoli, G.~Di Fratta, R.~Giorgio and A.~Pinamonti,
\emph{Necessary and sufficient conditions for the
Maz'ya--Shaposhnikova formula in (fractional) Sobolev spaces}, to appear in NoDEA Nonlinear Differential Equations Appl. 
\href{https://arxiv.org/abs/2509.23226v1}{arXiv:2509.23226v1} (2025).
Theorem numbers cited here refer to this preprint. 

\bibitem{DFPper}
E.~Davoli, A.~Fanizza and M.~Picerni,
\emph{Closing the gap: Maz'ya--Shaposhnikova and asymptotics of fractional
perimeters}, \href{https://arxiv.org/abs/2605.03955}{arXiv:2605.03955} (2026).

\bibitem{Fog}
G.~Foghem,
\emph{Stability of complement value problems for $p$-L\'evy operators},
NoDEA Nonlinear Differential Equations Appl. \textbf{32} (2025),
Paper No.~1.

\bibitem{GS}
L.~Gennaioli and G.~Stefani,
\emph{Sharp conditions for the BBM formula and asymptotics of heat
content-type energies},
Arch. Ration. Mech. Anal. \textbf{250} (2026), Paper No.~8.

\bibitem{HanPinamontiXuZambanini2025}
B.-X. Han, A. Pinamonti, Z. Xu and K. Zambanini,
\emph{Maz'ya--Shaposhnikova meet Bishop--Gromov},
Potential Anal. \textbf{63} (2025), 513--529.
\href{https://doi.org/10.1007/s11118-024-10179-9}
{doi:10.1007/s11118-024-10179-9}.

\bibitem{KMX}
G.~E. Karadzhov, M.~Milman and J.~Xiao,
\emph{Limits of higher-order Besov spaces and sharp reiteration theorems},
J. Funct. Anal. \textbf{221} (2005), 323--339.

\bibitem{KSS}
A.~Kubin, G.~Saracco and G.~Stefani,
\emph{On the $\Gamma$-limit of weighted fractional energies},
Proc. Roy. Soc. Edinburgh Sect. A, published online (2025).
\href{https://doi.org/10.1017/prm.2025.10100}{doi:10.1017/prm.2025.10100}.

\bibitem{LZ}
L.~Liu and Q.~Zhang,
\emph{Pointwise and $\Gamma$-convergence of BBM and MS formulae for
nonlocal Besov type energies},
\href{https://arxiv.org/abs/2611.40279}{arXiv:2611.40279} (2026).

\bibitem{MS}
V.~Maz'ya and T.~Shaposhnikova,
\emph{On the Bourgain, Brezis, and Mironescu theorem concerning
limiting embeddings of fractional Sobolev spaces},
J. Funct. Anal. \textbf{195} (2002), 230--238.
Erratum: J. Funct. Anal. \textbf{201} (2003), 298--300.

\bibitem{NTYYZ}
E.~Nakai, M.~Tang, D.~Yang, W.~Yuan and C.~Zhu,
\emph{Maz'ya--Shaposhnikova representation of quasi-norms of ball
quasi-Banach function spaces on spaces of homogeneous type with weak
reverse doubling property}, Bull. Sci. Math. \textbf{214} (2027),
Paper No.~103911 (published online 2026).
\href{https://doi.org/10.1016/j.bulsci.2026.103911}{doi:10.1016/j.bulsci.2026.103911}.

\bibitem{Pinamonti2026}
A.~Pinamonti,
\emph{Decoupling and Tail Laws for Small-Order Metric-Valued Nonlocal
Energies: A Structural View of the Maz'ya--Shaposhnikova Formula},
\href{https://arxiv.org/abs/2610.01958}{arXiv:2610.01958} (2026).


\bibitem{Ponce}
A.~C. Ponce, \emph{A new approach to Sobolev spaces and connections to
$\Gamma$-convergence}, Calc. Var. Partial Differential Equations
\textbf{19} (2004), 229--255.

\bibitem{Triebel}
H.~Triebel, \emph{Theory of Function Spaces}, Monographs in Mathematics,
vol.~78, Birkh\"auser, Basel, 1983.
\end{thebibliography}
\end{document}